\documentclass{aomart}
\usepackage{amssymb}
\usepackage{microtype}
\usepackage{tikz}
\usetikzlibrary{arrows.meta}
\ifdefined\pdfmapfile\pdfmapfile{+yhmath.map}\fi
\hypersetup{hidelinks,pdfauthor={Ruxiao Qian},pdftitle={Local jumps of Busemann functions in uniform last-passage percolation}}
\newtheorem{theorem}{Theorem}[section]
\newtheorem{proposition}[theorem]{Proposition}
\newtheorem{lemma}[theorem]{Lemma}
\newtheorem{corollary}[theorem]{Corollary}
\theoremstyle{definition}

\numberwithin{equation}{section}
\fancypagestyle{firstpage}{\fancyhf{}\fancyhead[C]{\scriptsize PREPRINT\quad $\cdot$\quad 23 DECEMBER 2026}\fancyfoot[C]{\footnotesize\thepage}}
\title[Local jumps of Busemann functions]{Local jumps of Busemann functions in uniform last-passage percolation}
\author{Ruxiao Qian}
\date{}
\copyrightnote{}
\doinumber{}
\newcommand{\pr}{\mathbb P}
\newcommand{\ex}{\mathbb E}
\newcommand{\Z}{\mathbb Z}
\newcommand{\R}{\mathbb R}

\newcommand{\ind}{\mathbf 1}
\newcommand{\ddiam}{\operatorname{diam}}
\newcommand{\disc}{\operatorname{Disc}}
\newcommand{\Bsl}{\mathcal B}
\newcommand{\ee}{\mathrm e}
\newcommand{\trc}{\mathcal P}
\newcommand{\cut}{\mathcal C}
\newcommand{\loc}{\mathcal I}
\newcommand{\ax}{\mathsf a}
\newcommand{\md}{\mathsf M}
\newcommand{\bth}{\mathsf B}
\newcommand{\rec}{\mathsf R}
\newcommand{\card}{\#}
\newcommand{\code}[1]{\texttt{\small #1}}
\begin{document}
\begin{abstract}
Consider directed last-passage percolation on the square lattice with
independent uniform vertex weights. For a fixed pair of vertices the
Busemann difference, as a function of direction, has a right-continuous
version that is almost surely a step function on every compact
subinterval of the interior directions. The number of discontinuities
there has a stretched-exponential tail. For the basic spatial increment
the bound is uniform in the vertex. We count changes on finite slope
grids by tracing the first disagreement between two backward geodesics.
A packing estimate in a single environment bounds the density of
disagreements that survive to a given age. To control high
multiplicities we cut the traces at depths determined by the gaps
between slopes and resample outside disjoint deterministic regions.
For an interval of slopes of length $\delta$ in a fixed compact
set the expected count is $O(\delta^{1/3})$. For an increment of
$L$ spatial steps and a fixed nondegenerate interval the
expected count has order $\sqrt L$, with a stretched exponential
upper tail on this scale. A Lean development verifies the local
jump theorem and the spatial lower bound.
\end{abstract}
\maketitle

\section{The jump condition}\label{s:intro}
Two geodesics in nearby directions can remain together for many
steps. At a given vertex their first steps can change only once as the
direction varies. This elementary order property leaves open whether
the \emph{values} of the associated Busemann differences can vary
continuously, or change infinitely often in a bounded range of slopes.
We study this question for independent uniform weights.

Let $\omega=(\omega_z)_{z\in\Z^2}$ have product law with one-site
marginal uniform on $[0,1]$. Write $e_1=(1,0)$ and $e_2=(0,1)$.
For $x\le z$ in coordinate order put
\[
 G(x,z)=\max_{\pi:x\to z}\ \sum_{u\in\pi\setminus\{z\}}\omega_u,
\]
where the steps of $\pi$ belong to $\{e_1,e_2\}$. The origin of each
step is charged. Identify $v\in(0,1)$ with $(v,1-v)$, and write
$z\to v$ when $\|z\|_1\to\infty$ and
$z/\|z\|_1\to(v,1-v)$. For each deterministic $v$ the limits
\begin{equation}\label{eq:limit}
 B^v(x,y)=\lim_{z\to v}\{G(x,z)-G(y,z)\}
\end{equation}
exist almost surely for all $x,y$ and all such sequences. We use the
uniform-model results in Section~\ref{s:input} for this assertion and
for the parametrization below.

Write $g(v)$ for the limiting passage value per step in direction $v$.
The map $v\mapsto g'(v)$ is a decreasing homeomorphism of $(0,1)$
onto $\R$. Let $v(d)$ be its inverse and set
\[
 \Bsl_d(x,y)=B^{v(d)}(x,y),\qquad J_x(d)=\Bsl_d(x,x+e_1-e_2).
\]
For a function $f$ on an open interval, write
$N(f;I)=\card(I\cap\disc f)$, where continuity is tested in the
ambient domain, including at the endpoints of $I$. A locally finite
step function is constant between successive points of a locally finite
set. All right-continuous versions below take the value on the right.

\begin{theorem}\label{th:main}
There are jointly measurable versions $\Bsl^+_d(x,y)$ in slope and
$B^{v,+}(x,y)$ in direction on the original product space.
Almost surely, simultaneously for every $x,y\in\Z^2$, both functions
of the parameter are right-continuous locally finite step functions.
At each fixed parameter, almost surely all pairs are continuous there
and the corresponding field agrees with \eqref{eq:limit}.

Put $J_x^+(d)=\Bsl_d^+(x,x+e_1-e_2)$. For every compact interval
$I\subset\R$ there are $C,\gamma,\beta>0$ such that
\begin{equation}\label{eq:tail}
 \sup_{x\in\Z^2}\pr\{N(J_x^+;I)\ge t\}
       \le C\exp(-\gamma t^\beta),\qquad t\ge0.
\end{equation}
For each fixed pair $x,y$ the same bound holds for
$N(\Bsl^+_{\cdot}(x,y);I)$ and for $N(B^{\cdot,+}(x,y);D)$, with
$D$ any compact subinterval of $(0,1)$ and constants allowed to
depend on the pair and on the interval. All these counts have finite
moments of every real order $q\ge0$.
\end{theorem}

The change from direction to slope reverses the order. In terms of
left limits, the two conventions satisfy
\[
 B^{v,+}(x,y)=\Bsl^-_{g'(v)}(x,y),\qquad
 B^{v,-}(x,y)=\Bsl^+_{g'(v)}(x,y).
\]
At a random jump the two values differ. Local finiteness concerns
a fixed pair. In fact the union over all spatial edges is dense.

\begin{corollary}\label{cor:jump}
For the uniform model the Busemann jump condition of
Janjigian, Rassoul-Agha and Sepp\"al\"ainen
\cite[condition (3.5)]{geometry} holds. In particular the
Stieltjes measure of a monotone edge increment is locally a finite
sum of atoms.
\end{corollary}

\begin{proof}
Pull the full-probability event on the weights back to the extended
space of \cite{geometry} by the coordinate projection. At each
direction $v(q)$, $q\in\mathbb Q$, the shape is differentiable
and has a unique contact for its supporting slope by
Corollary~\ref{b:contact}. Thus \cite[(2.11) and Th.~A.1(k),(l)]{geometry}
and \eqref{eq:limit} identify the fields on this countable dense
set, simultaneously for all pairs. The one-sided limits of the
monotone edge processes, then the finite signed sums representing
arbitrary pairs, identify both versions everywhere. In the increasing
direction convention the difference at $v$ is
$\Bsl^-_{g'(v)}(x,y)-\Bsl^+_{g'(v)}(x,y)$.
On a slightly larger compact interior interval the total variation
of each signed measure in \cite[(3.1)--(3.2)]{geometry} is supported
on a finite union of finite sets by Theorem~\ref{th:main}.
Cancellation can only shrink this support. Every support point is
therefore isolated, simultaneously for all pairs.
\end{proof}

\subsection{Related work and scope}
Stationary cocycles and directional limits in the corner growth
model were studied in \cite{stationary}. Strong existence and
uniqueness of the tilt-indexed process are established in
\cite{tilt}. For the exponential model Fan and Sepp\"al\"ainen
\cite[Th.~3.4]{fan} obtained a Poisson description of the jumps at
a horizontal edge. See \cite{geometry} for the geometric consequences
of the jump condition, and \cite{shape,common} for differentiability
and common-direction geodesics. The December 8 version of
\cite[Sec.~1.3]{common} discusses work in progress on jumps in
nonsolvable models. Hassler \cite{leeds} announced small-interval
probability bounds under a uniform curvature assumption, locally
at a deterministic set of directions of full Lebesgue measure.

There is a close antecedent in the public research notes
\cite{notes}. Theorems 37 and 38 there give conditional results
on local finiteness and all finite moments for a real-weight model
including the uniform law. Their hypothesis (MV76) concerns the
first absolute moment of a centered horizontal increment.
Section~\ref{s:compare} derives that estimate with exponent $1/2$
from the finite-scale bounds used here. In particular, the scope
of the earlier results should be assessed together with the later
estimates in \cite{landscape}. We claim no priority for the
qualitative jump condition or the all-moments conclusion. The
distinction in \eqref{eq:tail} is control of the growth of the
moments as their order increases.

The unpublished working draft \cite{draft} proposes a stretched
exponential bound and further results for bounded atomless weights.
We develop its counting argument for the uniform law, prove the
finite-scale estimates used in this specialization and supply a
formal verification of Theorem~\ref{th:main}. We do not use process
convergence to the directed landscape. No assertion is made at an
axis or for general weight distributions. In
Section~\ref{s:spatial} we bound the unweighted intensity on a
slope interval of length $\delta$ by $C\delta^{1/3}$ and prove
matching bounds of order $\sqrt L$ in expectation for an increment
of $L$ spatial steps on a fixed nondegenerate interval.
Section~\ref{s:formal} records the scope of the formal verification.

\subsection{Why count ages?}
For two slopes, trace both maximizing paths backward from each
terminal. The first different choice of parent creates a new value
of the difference of the two heights. Call the site of this choice a
\emph{birth}. Many terminals can carry one birth, but precisely one
of them is the leftmost. Counting these representatives converts a
question at a single spatial edge into a question about births
surviving across a space-time region. The region has a factor of
time in its volume. This factor will give a summable estimate even
after covering the slope interval.

A summable estimate suffices for local finiteness. The tail in
\eqref{eq:tail} requires a second argument. Many changes of comparable
age force either many distinct paths through one characteristic
window or many separated windows with at least one change each.
The second alternative is delicate because the geodesics all use
the same weights. Sections~\ref{s:localize} and~\ref{s:band} handle it
by moving the receiving site of a birth to an earlier layer.

\section{Stationary paths and finite scales}\label{s:input}

\subsection{The common array}
Use space-time coordinates $(t,i)$ and put $\sigma(t,i)=(i,t-i)$.
Reflecting both coordinates turns the convention for $G$ into one
that charges arrivals. In these coordinates let
\[
 U_{t,i}=\omega_{-\sigma(t,i)},\quad
 H^d_t(i)=\Bsl_d(-\sigma(t,i),0),
\]
\[
 u^d_t(i)=H^d_t(i)-H^d_t(i-1)=J_{-\sigma(t,i)}(d).
\]
We use Lemmas~\ref{lem:stat} and~\ref{lem:stationary-agreement}
and Corollary~\ref{b:contact} as follows. At any countable set of deterministic slopes the
limits \eqref{eq:limit} hold simultaneously. The resulting cocycles
are translation covariant, have the recovery property
\begin{equation}\label{eq:recov}
 \min_{j=1,2}\Bsl_d(x,x+e_j)=\omega_x,
\end{equation}
and satisfy $\ex u^d_t(i)=d$. In particular,
\begin{equation}\label{eq:update}
 H^d_t(i)=U_{t,i}+
           \max\{H^d_{t-1}(i-1),H^d_{t-1}(i)\}.
\end{equation}
The absolute height uses a reference vertex. It is its differences
that are stationary. Spatial differences on layer $t$ depend only on
weights at times $\le t$, as is seen by taking differences of passage
values with a common remote endpoint.

Follow the maximizing parent in \eqref{eq:update} backward. On a tie choose the parent
of smaller index. A tie at a specified choice has probability zero. Indeed the preceding spatial
difference contains the difference of two independent continuous
weights added to a quantity determined by earlier layers. Also, for
any two fixed finite endpoints the maximizing path is unique almost
surely, by conditioning on a weight belonging to just one of two
competing paths. We take the countable intersection of these events.
Every section of a backward trace is a finite geodesic, by iterating
\eqref{eq:update}.

The increments $u^d_t(i)$ are nondecreasing in $d$. This is the
planar crossing inequality for the finite passage differences with
ordered remote endpoints, followed by \eqref{eq:limit} and reversal
of the direction order. In particular the parent is nondecreasing
in $d$. It is also nondecreasing in $i$, since either possible parent
of $i$ is at most either possible parent of $i+1$. Iteration gives
both orders at every backward depth. For deterministic $d$ the trace
from a fixed terminal has asymptotic displacement $-v(d)$ per
backward step. Equivalently, in the original coordinates its direction
is $(v(d),1-v(d))$. The strict contact of the supporting line
identifies this direction.

\subsection{The estimates used below}
Fix a compact slope interval and work, when necessary, in a fixed
larger compact interval. Constants $c,C$ can change from line to
line and are uniform on the smaller interval. Write $X\asymp Y$ if
$cY\le X\le CY$. For a path $\pi$ of $n$ steps with spatial
displacement $y$ put
\[
 b(d)=\max_{0\le v\le 1}\{g(v)-dv\},\qquad
 S_d(\pi)=\sum_{\text{arrivals of }\pi} U_{t,i}-n b(d)-dy .
\]
Let $K_n(y)$ be the largest such score from $(0,0)$ to $(n,y)$.
Write $a^-=\max(0,-a)$. For a sufficiently large fixed integer
$r_0\ge10$ define
\begin{align}
 A_n(d)&=1+\max_{0\le h\le n}\ \min_{0\le y\le h}
                    \ex[K_h(y)^-],\label{eq:defA}\\
 W_n(d)&=\card\{y\in\{0,\dots,n\}:
                    -\ex K_n(y)\le r_0^4 A_n(d)\},\qquad
 w_n(d)=A_n(d)^2.\label{eq:defW}
\end{align}
Here $K_0(0)=0$. The negative part in \eqref{eq:defA} is taken
before expectation. The integer width $W$ will be used for counting
lattice sites, and the nondecreasing real width $w$ for choosing
cutoffs. Neither definition presupposes a fluctuation exponent.

\begin{proposition}[Finite-scale estimates]\label{prop:scale}
There are constants $K\ge1$, $0<\kappa<1/4$, $a_0,\delta,\eta>0$
and an integer $n_0\ge1$ with the following properties.

\smallskip\noindent
\textup{(i)} For $1\le h\le n$,
\begin{equation}\label{eq:scales}
 W_n\asymp w_n,\qquad n\le K W_n w_n,\qquad
 W_n\le n+1,\qquad
 \frac{w_n}{w_h}\le K(n/h)^{1-\kappa}.
\end{equation}
In particular $A_n\ge c n^{1/4}$ and $w_n\le C(n+1)$.

\smallskip\noindent
\textup{(ii)} For $n\ge n_0$ the following implications hold for $e\in\R$, with
$w_n=w_n(d)$ and $A_n=A_n(d)$.
\begin{align}
 |v(e)-v(d)|\le a_0 w_n/n
 &\ \Longrightarrow\
 |e-d|\le K/A_n,\quad w_n(e)\le K w_n,\label{eq:near}\\
 |e-d|\le\delta/A_n
 &\ \Longrightarrow\
 |v(e)-v(d)|\le K w_n/n,\quad w_n(e)\le K w_n.\label{eq:converse}
\end{align}

\noindent
\textup{(iii)} Given $W_n$ consecutive starting sites on a specified
layer and $n\ge n_0$, the probability that some path from those sites
of length $n$ with arbitrary endpoint has $S_d\ge -A_n$ is at most
$1-\eta$.

\smallskip\noindent
\textup{(iv)} Let $\ax_n^d(i)$ be the spatial coordinate of the
ancestor $n$ steps back from $(0,i)$. Then
\begin{equation}\label{eq:adj}
 R_n(d):=\pr\{\ax_n^d(-1)\ne\ax_n^d(0)\}\longrightarrow0\quad(n\to\infty)
\end{equation}
for each fixed $d$.
\end{proposition}

We also use a joint estimate for traces. The moving coordinate is
$\xi_d(t,i)=i-v(d)t$. The diameter $\ddiam_d\pi$ is the range of
this coordinate along $\pi$. A trace across a slab \emph{visits} a
window if the moving coordinate of at least one of its vertices
lies in the given interval. Both boundary layers are included.
Set
\begin{equation}\label{eq:local}
 \loc_n(d)=[d-\rho_n(d),d+\rho_n(d)],\qquad
 \rho_n(d)=\varepsilon A_n(d)/W_n(d)
\end{equation}
for a sufficiently small fixed $\varepsilon>0$.

\begin{proposition}[Characteristic windows]\label{prop:visitor}
Fix a slab of length $n\ge1$, a deterministic window of width $W_n(d)$
and any finite set of slopes in $\loc_n(d)$. For $z\ge1$, except
on an event of probability at most $C\exp(-c\sqrt z)$, every stationary
trace of those slopes across the slab visiting the window satisfies
\begin{equation}\label{eq:visit}
 \ddiam_d\pi\le CzW_n(d),\qquad |S_d(\pi)|\le CzA_n(d).
\end{equation}
The constants do not depend on the number of slopes or terminals.
\end{proposition}

\subsection{Proof of the estimates}
We give the finite-scale arguments in
Appendices~\ref{app:strip}--\ref{app:visits}. We specify here the
order in which the estimates are proved, since using uniqueness of
the contact too early would make the argument circular.
The approach to passage estimates and stationary profiles follows
\cite{landscape,strong,draft}.

\begin{proof}[Proof of Proposition~\ref{prop:scale}\textup{(i)--(iii)}]
Start with the bounds for independent weights through
Lemma~\ref{a:record}. At this stage $g$ is concave and a contact
can be any maximizer of $g(v)-dv$. Lemma~\ref{lem:stat} constructs
a stationary field with centered moments \eqref{a:profile} without
assuming a unique contact. Lemmas~\ref{a:width} and~\ref{a:time}
then give $A_n^2\le CW_n$ and $n\le CW_n A_n^2$. These are the
one-sided estimates needed for differentiability and identification
of the stationary field in Lemma~\ref{lem:stationary-agreement}.

The insertion argument of Lemma~\ref{lem:insert} gives
\eqref{a:variance}. We can now apply Proposition~\ref{a:upper}
to obtain the reverse comparison and the common loss over the
full time, collected in Lemma~\ref{lem:scale-close}. Taking $B=2$
there proves \textup{(iii)}. The definition gives $W_n\le n+1$.
Corollary~\ref{b:contact} and Lemmas~\ref{b:power} and~\ref{b:near}
give the remaining power and direction comparisons in
\textup{(i)} and \textup{(ii)}. In the second implication of
\textup{(ii)}, use \eqref{b:slope} followed by \eqref{b:vel}.
All widths are defined with one choice of $r_0$ on the enlarged
compact interval.
\end{proof}

Proposition~\ref{prop:visitor} follows by comparing the stationary
profiles at the two outside slopes with the optimal paths at the
center slope in Appendix~\ref{app:visits}. We then use the packing
bound of Section~\ref{s:packing} there to prove
Proposition~\ref{prop:scale}\textup{(iv)}. The first use of
\textup{(iv)} is in Section~\ref{s:intensity}.

For later reference, $A_{n+h}\le A_n+A_h$. Split each length at
most $n+h$ into lengths at most $n,h$ and concatenate optimizers
at displacements minimizing the corresponding expectations of
negative parts. Use $(x+y)^-\le x^-+y^-$ and stationarity of the
array. In particular $w_{h+1}\le4w_h$ for $h\ge1$.

\section{Counting paths in one environment}\label{s:packing}

For related two-interval arguments and counts with varying means
in the same environment see \cite[Th.~32]{notes}. Here we need the
number of distinct entire middle sections, since a split can occur
at any layer of that section.

\subsection{Two outer intervals}
Consider a finite family $\trc$ of geodesics across $[0,3m]$ in a
common array with unique finite geodesics. Let $\md$ be the number
of distinct restrictions to $[m,2m]$, recording every vertex including
both ends. Let $P_1,P_2$ denote the maximum numbers of vertex-disjoint
restrictions to $[0,m]$ and $[2m,3m]$, respectively.
Call $(t,i)$ with $m<t\le 2m$ a split if two members pass through
$(t,i)$ and the same vertex at time $2m$, but use different parents
at time $t-1$. Write $S$ for the number of distinct split sites and
$L$ for the number of sites occupied at time $2m$.

\begin{lemma}\label{lem:pack}
Sample by sample,
\begin{equation}\label{eq:pack}
 S+L\le\md\le P_1P_2.
\end{equation}
\end{lemma}
\begin{proof}
The empty family is immediate. Choose one representative of each
middle restriction. Partially
order them by strict left-to-right separation throughout $[0,m]$.
Give a representative rank equal to the largest cardinality of a
chain ending there. A chain has at most $P_1$ elements. Paths of
the same rank meet in the first interval, since disjoint paths
cannot exchange order. If two of them also met in the last interval,
uniqueness between the two meetings would identify their middle
restrictions. Hence each rank has at most $P_2$ elements.

Group the middle restrictions by their vertex at time $2m$.
Within a group form the tree of backward prefixes, with one leaf per
restriction. Uniqueness forces the two witnesses of each split to
agree from the upper vertex down to that split. Assign each distinct split to the branching node in one witnessing
group, even if more than one group works. A node represents just
one site, so this assignment is injective.
A finite rooted tree with $l$ leaves has at most $l-1$ branching
nodes. Sum over the $L$ groups.
\end{proof}

\begin{figure}[tb]
\centering
\begin{tikzpicture}[x=1.02cm,y=.345cm,>=Latex,font=\small]
\fill[black!6] (-3.25,4) rectangle (3.25,8);
\foreach \t/\lab in {0/0,4/m,8/2m,12/3m}{
 \draw[black!47,thin] (-3.25,\t)--(3.25,\t);
 \node[left] at (-3.32,\t) {$\lab$};
}
\draw[black!40,densely dotted] (0,0)--(0,12);
\draw[very thick,line join=round]
 (-2,0)--(-1.5,1)--(-1,2)--(-1.5,3)--(-1,4)--(-.5,5)--(0,6)
 (1,0)--(1.5,1)--(1,2)--(1.5,3)--(1,4)--(.5,5)--(0,6)
 (0,6)--(-.5,7)--(0,8)--(.5,9)--(0,10)--(-.5,11)--(0,12);
\foreach \x/\t in {-2/0,1/0,-1/4,1/4,-.5/5,.5/5,0/8,0/12}
 \fill (\x,\t) circle (1.5pt);
\filldraw[thick,fill=white] (0,6) circle (2.4pt);
\draw[thin,->] (1.30,6.65)--(.13,6.08);
\node[right] at (1.23,6.86) {$w=(t,i)$};
\node[right] at (.18,11.4) {common trace};
\node at (-2.12,2.08) {$r$};
\node at (2.08,2.08) {$s$};
\draw[->,thin] (3.6,4.35)--(3.6,7.65);
\node[right] at (3.63,6) {$t$};
\end{tikzpicture}
\caption{A birth visible in the middle restriction. Time increases
upward, and traces are followed downward. The horizontal coordinate
in the drawing is $i-t/2$. The two parents of $w$ are distinct.}
\label{fig:middle}
\end{figure}
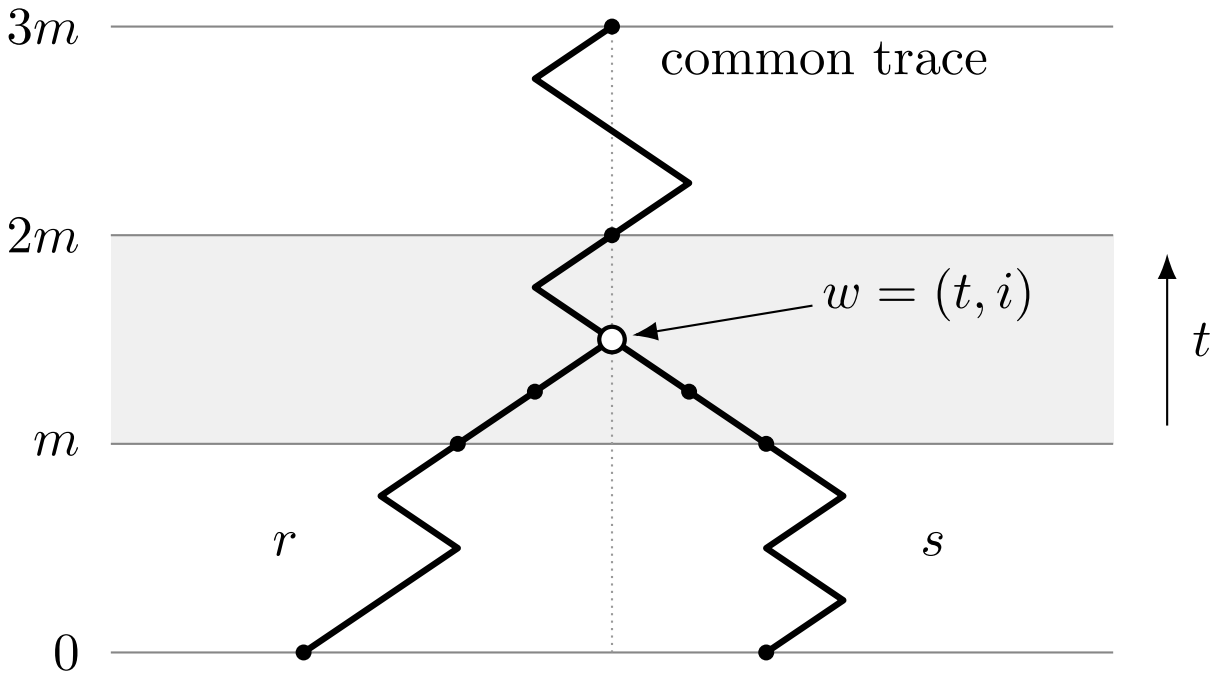

\subsection{Joint packing and measurability}\label{s:joint}
Take now all traces of a finite deterministic set of slopes in
$\loc_{3m}(d)$ visiting one given window of width $W_{3m}(d)$.
Write $\varepsilon_0$ for an admissible constant in
Proposition~\ref{prop:visitor}. If $A_n^2\le C_2W_n$ and
$W_n\le C_3 A_n^2$, take $\varepsilon\le\varepsilon_0/(C_2 C_3)$
in \eqref{eq:local} from now on. Then
$\rho_{3m}\le\varepsilon_0 A_m/W_m$ by monotonicity of $A_m$. There are only finitely many possible terminal positions.
Indeed $\xi_d$ changes by at most one per step, so the terminal
coordinate lies at distance at most $3m$ from the window. For each
terminal there are at most $2^{3m}$ path candidates. Selection of a
candidate is a finite conjunction of measurable parent comparisons.
Visiting the window is a condition on its vertex list.

Consequently the set of active paths is a measurable random subset
of a fixed finite set. Taking images under restriction, checking
distinctness, and maximizing over disjoint subfamilies are functions
on its power set. This proves measurability of each count in
\eqref{eq:pack}. The parent comparisons themselves
can depend on the infinite past.

\begin{proposition}\label{prop:pack}
For all $m\ge1$ and all integers $\ell\ge1$,
\begin{equation}\label{eq:packtail}
 \pr\{\md\ge\ell^{20}\}\le C\exp(-c\sqrt\ell).
\end{equation}
In particular $\ex\md$ is bounded independently of the slope set,
the window and $m$.
\end{proposition}
\begin{proof}
Write $A=A_m(d)$ and $W=W_m(d)$. By \eqref{eq:scales} these
scales are comparable with those at $3m$. Apply
Proposition~\ref{prop:visitor} with $z=\ell$. The paths are confined
to a deterministic enlargement of the window of width $C\ell W$.
Cover this enlargement by $O(\ell)$ windows of width $W$ and apply
the proposition on each of the two outer slabs of length $m$.
The radius comparison above permits this second application.
Except on a set of probability $C\exp(-c\sqrt\ell)$, both outer
sections of every active path thus have score at least $-C\ell A$.

Fix one outer slab. If it admits $\ell^{10}$ disjoint sections on
this event, counting at a single layer gives
$\ell^{10}\le C\ell W+1$ and hence $m\ge c\ell^9$. For large
$\ell$ partition the slab into $\ell^4$ strips of integer lengths
$h$ differing by at most one. Then $h\ge n_0$ and
\[
 W_h\ge c W/\ell^4,\qquad A_h\ge c A/\ell^2
\]
by \eqref{eq:scales}. Every section has at least one strip on which
its score is at least $-A_h$. Otherwise additivity of scores gives
a total below $-c\ell^2 A$, a contradiction.

Group the possible starting positions of such a strip into bins of
$W_h$ consecutive sites, padding the final bin if necessary. Each
strip needs at most $C\ell^5$ bins. There are at most $C\ell^9$
strip-bin choices, so some fixed choice has at least $c\ell$
disjoint high-scoring paths.

For a fixed strip and bin, the event of a qualifying path is a finite
union over paths in the forward cone of the bin. Its probability is
at most $1-\eta$ by Proposition~\ref{prop:scale}(iii). The arrivals
of a qualifying path witness that event regardless of the other
weights. Distinct disjoint sections supply disjoint witnesses.
The product-space disjoint-occurrence inequality
\cite[Th.~6, (21), and Cor.~7]{bkr} on the completed finite
product bounds the probability of $j$ such occurrences by
$(1-\eta)^j$. One may project to a fixed finite rectangle containing
the cones in question. Its weights have the required product law. Existence of such a
tuple of paths is itself a finite union of Borel events.
The good event and the selection of stationary winners have been used
only to deduce a containment in the finite witnessed event, so no
conditional product law is required.

A union bound costs at most $C\ell^9(1-\eta)^{\lceil c\ell\rceil}$
for each outer slab, in addition to the exceptional probability.
If $\md\ge\ell^{20}$ then $P_1$ or $P_2$ is at least $\ell^{10}$ by
Lemma~\ref{lem:pack}. This proves \eqref{eq:packtail} after adjusting
the constants for bounded $\ell$. Summing the tail gives the claim
about the mean.
\end{proof}

\section{The intensity of surviving births}\label{s:intensity}

The averaging over translates in \cite[(MV103)]{notes} is related
to the following identity. Following \cite{draft}, we keep the
exact age and the leftmost terminal at that age.

\subsection{An exact identity}
Fix deterministic $r<s$ and put $Z_t(i)=H^s_t(i)-H^r_t(i)$.
Each $Z_t$ is nondecreasing in $i$. If the parents chosen at $(t,i)$
differ, the $r$-parent is $i-1$ and the $s$-parent is $i$. Strict
preference in the two maxima of \eqref{eq:update} gives
\begin{equation}\label{eq:birth}
 Z_{t-1}(i-1)< Z_t(i)< Z_{t-1}(i).
\end{equation}
This is a birth for $[r,s]$. At all other sites $Z$ copies the value
at the common parent. Let $\bth_w(r,s;k)$ be the event that $w$ is
a birth and some terminal $k$ layers later has its two traces
coincident all the way down to $w$. For $k=0$ only the birth is
required. Set $p_k(r,s)=\pr(\bth_{(0,0)}(r,s;k))$.

\begin{lemma}\label{lem:identity}
For every $r<s$,
\begin{equation}\label{eq:identity}
 \pr\{u^s_0(0)\ne u^r_0(0)\}=\sum_{k\ge0}p_k(r,s).
\end{equation}
\end{lemma}
\begin{proof}
For every terminal at time zero follow both traces back at most $n$
steps. Label the terminal by the first birth encountered at depths
$0,\ldots,n-1$, or by its common ancestor at depth $n$ if there
was no such birth. Each nonempty label class is a finite interval.
Indeed the step bound gives finiteness. Between two terminals with
a common label, both traces of an intermediate terminal must reach
the label site by order. They cannot have separated earlier in the
backward traversal, by uniqueness between the same endpoints.

The value of $Z_0$ is constant on a class. The value of a birth
class differs from that of every other class. On its birth layer
the values of other births are in disjoint open intervals in
\eqref{eq:birth}. Any surviving older label has a representative on
the preceding layer whose value has been copied and lies outside
this open interval. Comparing at the younger birth proves the claim.

It follows that the left endpoint of each birth class is a strict
increase of $Z_0$, and that every strict increase starts some class.
Let each birth at depth $k<n$ with a nonempty class send one unit
to its left endpoint. By translation the expected number received
at $(0,0)$ from that depth is $p_k(r,s)$. In detail, sum the
transfer probabilities over senders, translate each sender to the
origin, and use that a surviving birth sends to exactly one site.
All the sums at a fixed depth are finite.

The remaining class starts use distinct $r$-ancestors at depth $n$.
On an interval of $L+1$ terminals their expected number is at most
$1+LR_n(r)$. Divide by $L+1$ and let $L$ tend to infinity. Since
a strict increase at zero means $u^s_0(0)>u^r_0(0)$, we have
\[
 0\le \pr\{u^s_0(0)>u^r_0(0)\}-\sum_{k<n}p_k(r,s)\le R_n(r).
\]
Indeed the difference is the probability of a strict increase
without receipt from a birth at depth less than $n$. A residual
class can start without a strict increase. Now use \eqref{eq:adj}.
\end{proof}

We say a site \emph{receives} a birth of age $k$ for a cell $[r,s]$
if it is the leftmost terminal of that birth class on the layer
$k$ steps after the birth. Write $\rec_{t,i}(r,s;k)$ for the event.
This definition is independent of the truncation once $n>k$.
It has probability $p_k(r,s)$. For each fixed cell and terminal,
almost surely a changed increment receives exactly one birth,
by the lemma and disjointness of the events over $k$.

\subsection{A space-time count}\label{s:birth}
A site can be a birth for at most one of any finite collection of
nondegenerate slope intervals with pairwise disjoint interiors. This
follows from the order of the parent as a function of slope, also
when cells share endpoints. Furthermore, if a surviving birth is
witnessed by a terminal, subdivision of the cell preserves that birth
in exactly one subcell. Up to the birth all intermediate traces are
squeezed between the two identical traces, and precisely one subcell
changes parent there. The witness is preserved, though the leftmost
receiver can change.

\begin{proposition}\label{prop:birth}
Let $[r_j,s_j]$ be finitely many such intervals. If all lie in
$\loc_{3m}(d)$ and $k\ge2m$, then
\begin{equation}\label{eq:localbirth}
 mW_{3m}(d)\sum_j p_k(r_j,s_j)\le C .
\end{equation}
If all lie in a fixed compact slope interval $I$, then for $k\ge0$
\begin{equation}\label{eq:birthglobal}
 \sum_j p_k(r_j,s_j)\le C_I(k+1)^{-5/4}.
\end{equation}
\end{proposition}
\begin{proof}
For the first estimate take $W=W_{3m}(d)$ and count sites
\[
 \mathcal Q=\{(t,i)\in\Z^2:m<t\le2m,\quad 0\le i-v(d)t<W\}.
\]
There are exactly $mW$ of them. A birth at such a site surviving
$k\ge2m$ steps has a common extension up to time $3m$, by truncating
its witness. Continue both traces back from there to zero. They
visit the specified window, and the middle restrictions exhibit the
split, including the two parents even when $t=m+1$.
See Figure~\ref{fig:middle}. Distinct counted site-cell pairs give
distinct split sites by the exclusivity just proved. In a single
sample,
\[
 \sum_{w\in\mathcal Q}\sum_j\ind_{\bth_w(r_j,s_j;k)}
 \le S\le\md.
\]
Translation invariance and Proposition~\ref{prop:pack} give
\eqref{eq:localbirth}.

For \eqref{eq:birthglobal} use exclusivity at the origin when
$k=0,1$. Otherwise put $m=\lfloor k/2\rfloor$ and
$R(d)=\rho_{3m}(d)$. For this fixed $m$ the radii are bounded above
and away from zero uniformly on $I$, by \eqref{eq:scales}.
Subdivide until every length is less than half a uniform positive
lower bound on the radii. The sum of survival probabilities can only increase under
this operation.

Choose a remaining left endpoint $d$ of largest radius, charge to it
all remaining cells with left endpoints within $R(d)/2$ of $d$,
and remove them. Repeat until there are no cells left. Each group
lies in $\loc_{3m}(d)$. The intervals of radii $R(d)/4$ about
chosen centers have disjoint interiors, by the order of selection.
Their union lies in a fixed enlargement of $I$, so the sum of the
chosen radii is bounded. For $A=A_{3m}(d)$, $W=W_{3m}(d)$,
\[
 \frac{(k+1)^{5/4}}{mW}\le C\frac{m^{1/4}}{W}
 \le C\frac{A}{W}=C\varepsilon^{-1}R(d).
\]
Multiply \eqref{eq:localbirth} by $(k+1)^{5/4}/(mW)$ and sum over
the chosen groups.
\end{proof}

\section{From grids to jumps}\label{s:versions}
For an ordered finite grid $\mathcal D=\{d_0<\cdots<d_l\}$ in $I$,
write
\[
 X(\mathcal D)=\sum_{j=1}^l
     \ind_{\{u^{d_j}_0(0)\ne u^{d_{j-1}}_0(0)\}}.
\]
By \eqref{eq:identity} and \eqref{eq:birthglobal},
\begin{equation}\label{eq:first}
 \sup_{\mathcal D\subset I}\ex X(\mathcal D)
 \le C_I\sum_{k\ge0}(k+1)^{-5/4}<\infty .
\end{equation}
Refining an ordered grid cannot decrease its change count. For
monotone data this count is the number of distinct values minus one
on a nonempty grid. Exhaust the rationals of a compact interval
with rational endpoints by increasing finite sets. Monotone
convergence and \eqref{eq:first} give a finite image almost surely.
Intersect over such intervals and over all sites.

On this event define
\begin{equation}\label{eq:right}
 J_x^+(d)=\inf_{\substack{q\in\mathbb Q\\q>d}}J_x(q),\qquad
 J_x^-(d)=\sup_{\substack{q\in\mathbb Q\\q<d}}J_x(q).
\end{equation}
These expressions are jointly measurable by countable operations.
One can set the versions to zero on the measurable exceptional set.
Finite image on slightly larger intervals gives local step functions
with the indicated one-sided conventions. For a fixed real $d$ we
can include it among the deterministic slopes in the coupling. Order
then sandwiches $J_x(d)$ between the two limits. Integrable values
at two fixed bracketing slopes dominate the approximating sequences,
so $\ex J_x^\pm(d)=d$. All three values coincide almost surely.
This proves continuity at each deterministic parameter.

For a fixed $I=[a,b]$ with $a<b$, take nested finite grids containing
the endpoints with dense union. On the event of simultaneous
agreement with \eqref{eq:right} on their union, the change counts
increase to the number of jumps in $(a,b]$. Indeed, once the grid
separates the finitely many successive jumps, each jump is seen
exactly once. The correction for $a$ is
$\ind_{\{J_x^-(a)\ne J_x^+(a)\}}$, a measurable variable that
vanishes almost surely. The same correction handles $a=b$. This
identifies the measurable count with actual discontinuities, including
endpoints. The argument also gives, for $a<b$,
\begin{equation}\label{eq:mass}
 \ex\sum_{a<d\le b}\bigl(J_x^+(d)-J_x^-(d)\bigr)=b-a
\end{equation}
by telescoping. This identity concerns the total size of the jumps.
For the tail of their number we return to finite grids.

\section{Localizing a change of given age}\label{s:localize}
The separation argument of \cite[Ths.~29 and 38]{notes} uses
independent replacements in disjoint regions. For the birth events
we need to move the receiving position to the cut before making
the replacement.

Fix $m\ge2$. For a finite family $\mathcal J$ of cells of the grid
let $X_m(\mathcal J)$ count cells for which $(0,0)$ receives a birth
of age $2m\le k<4m$. Write $E(\mathcal J)=\{X_m(\mathcal J)>0\}$.
Throughout this section both endpoints of every cell of $\mathcal J$
are within $c_*/A_m(d)$ of one deterministic slope $d$. The constant
$c_*>0$ is chosen small uniformly on $I$. We will also use the fixed
enlargement of $I$ for two outer slopes.

\begin{lemma}\label{lem:smallcell}
For integers $\ell\ge1$,
\[
 \pr\{X_m(\mathcal J)\ge\ell^{20}\}
       \le C\exp(-c\sqrt\ell).
\]
\end{lemma}
\begin{proof}
Use the slab $[-6m,0]$ with middle interval $[-4m,-2m]$ and a
window containing the terminal $(0,0)$. All the slopes lie in
$\loc_{6m}(d)$ for small enough $c_*$ by \eqref{eq:scales}. Each
counted cell gives a split at time $-k\in(-4m,-2m]$. Exclusivity
makes the sites distinct. Apply Lemma~\ref{lem:pack} and
Proposition~\ref{prop:pack} with $2m$ in place of $m$.
\end{proof}

The next estimate is for the probability of a hit after changing the
environment. For integers $s\ge1$ and $1\le h\le m$ define
\begin{align}
 F_d(s)&=\frac{s}{s\wedge m}w_{s\wedge m}(d),\nonumber\\
 \cut(d,h;R)&=\{(-s,i):s\ge h,\ |i+v(d)s|\le R F_d(s)\}.
 \label{eq:tube}
\end{align}
The width is nondecreasing. Beyond time depth $m$ it grows linearly.
All regions in \eqref{eq:tube} are deterministic.

\begin{lemma}[Transfer at a cut]\label{lem:transfer}
For $m\ge\max(n_0,2)$, $1\le h\le m$ and $z\ge1$, let $R=C_0 z$
for a sufficiently large constant $C_0$. There are measurable events
$G$ and $D$ with
\begin{equation}\label{eq:cost}
 \pr(G)\le C z\,\frac{w_h(d)}{w_m(d)},\qquad
 2\pr(D)\le C m^2\exp(-c\sqrt z)
\end{equation}
such that, whenever arrays $U,\widetilde U$ agree on $\cut(d,h;R)$
and both avoid $D$,
\[
 U\in E(\mathcal J)\quad\Longrightarrow\quad \widetilde U\in G.
\]
\end{lemma}

\begin{proof}
We first specify a good event for a single array. It includes the
full-probability conditions on limits, absence of ties, and directions
of traces at the finitely many slopes used in the proof. These
are measurable conditions. For example, convergence over all
remote endpoints in a direction can be tested at errors $1/j$
by requiring the bound at every sufficiently distant lattice point
in some cone of aperture $1/l$ about the direction, with $j,l$
positive integers. Trace speeds are ordinary sequence limits. Define
\[
 d_-=d-2c_*/A_m(d),\qquad d_+=d+2c_*/A_m(d).
\]
For $e=d_\pm$, \eqref{eq:converse}, monotonicity of $A_l$, and a
constant enlargement for $l<n_0$ give
\begin{equation}\label{eq:outer}
 w_l(e)\le Cw_l(d)\quad(1\le l\le m),\qquad
 |v(e)-v(d)|\le C w_m(d)/m.
\end{equation}
For any one prescribed terminal at either outer slope, require at
every backward length $l\ge1$ that the displacement from the
terminal differ from $-v(e)l$ by at most
\begin{equation}\label{eq:trav}
 Cz\max(1,l/m)^\kappa w_l(e).
\end{equation}
Proposition~\ref{prop:visitor} at slope $e$ bounds the total failure
probability by $Cm\exp(-c\sqrt z)$. Indeed each of the first $m$
lengths costs at most $C\exp(-c\sqrt z)$. For $jm<l\le(j+1)m$, $j\ge1$,
the bound per length is $C\exp(-c\sqrt z\,j^{\kappa/2})$, summable
in $j$ after reducing $c$.

The quantity in \eqref{eq:trav} is at most $C'zF_d(l)$. For $l>m$
this follows from \eqref{eq:scales} at $e$ and \eqref{eq:outer}
at $m$. The drift incurred in changing speed is at most $CF_d(l)$,
since $l w_m(d)/m\le K w_l(d)$ for $l\le m$. Enforce the bounds
first at terminals $-1$ and $0$ on layer zero at both outer slopes.
Order then places every trace of interest from those two terminals
at depth $h$ in the interval
\[
 I_h=\{i\in\Z:|i+v(d)h|\le C_1 z w_h(d)\}
\]
for a fixed $C_1$. Enforce the same bounds for the leftmost site of
$I_h$ at slope $d_-$ and the rightmost site at slope $d_+$, starting
at layer $-h$. For $C_0$ large the last two infinite traces lie in
$\cut(d,h;R)$, since $F_d(h),F_d(l)\le F_d(h+l)$. The complement
$D$ of these good conditions satisfies the second bound in
\eqref{eq:cost}.

We next show agreement at the cut. In either good array, fix a slope
$e$ of a cell endpoint. Choose a common sequence of remote vertices
at depths tending to infinity with spatial coordinates asymptotic to
$-v(e)$ times the depth. Eventually these vertices are strictly
between the outer traces in both arrays by the strict ordering of
the three speeds $-v(d_-)<-v(e)<-v(d_+)$. From any site of $I_h$ a finite maximizing path
back to such a vertex stays between the outer traces. Exiting and
returning would produce two meetings enclosing different geodesic
segments. The lattice sections of the tube are intervals, so each
maximizing path is confined to the tube.

The arrays therefore give identical passage values for these
endpoints, by using the two optimizers as competitors in the other
array. Uniqueness identifies the paths themselves. Taking passage
differences and passing to the limit gives equality of the height
differences within $I_h$ at this slope. For every fixed number of
steps, the maximizing choices of the finite paths stabilize to the
stationary choices by \eqref{eq:limit} and strict preference, one
step at a time. The entire backward traces from $I_h$ thus agree
between the arrays. This argument requires equality of the weights
only at depths at least $h$.

Suppose now that $U\in E(\mathcal J)$ through a cell $[r,s]$, a
birth $w$ and an age $k$. In $U$ let $i_1$ be the common position
of the traces from zero at depth $h$, and $i_0$ the position there
of the $r$-trace from $-1$. Along a backward $r$-trace $Z$ cannot
increase, by testing the $r$-parent in the other maximum. Hence
\[
 Z_{-h}(i_0)\le Z_0(-1)<Z_0(0)=Z_{-h}(i_1).
\]
Let $y$ be the leftmost terminal on layer $-h$ of the class of $w$
containing $i_1$. Then $i_0<y\le i_1$, so both $y-1$ and $y$ are
in $I_h$. At $y$ there is a strict change of increment and the
first split is $w$. Agreement at the cut transfers both facts to
$\widetilde U$. In particular $y-1$ cannot belong to that same
class in $\widetilde U$. Thus $y$ receives a birth of age $k-h$
there.

Take $G$ to be the union of such receiving events over $y\in I_h$,
cells in $\mathcal J$, and ages in $[m,4m)$. For
$m'=\lfloor m/2\rfloor$ we have $2m'\le m$,
$W_{3m'}(d)\asymp w_m(d)$, and all the cells lie in
$\loc_{3m'}(d)$ on decreasing $c_*$. For each site and age the sum
of the probabilities over the cells is at most $C/(m w_m(d))$ by
\eqref{eq:localbirth}. There are at most $C z w_h(d)$ sites and
$3m$ ages. This proves the first estimate of \eqref{eq:cost}.
\end{proof}

\subsection{Separating the regions}
We give a deterministic rule for choosing $h$. Take an integer
$q\ge1$ so large that $2RK\le a_0 q^\kappa$, with $K$ enlarged
to cover the constants in \eqref{eq:scales}. Then there is a fixed
$D_0$ such that
\begin{equation}\label{eq:disjoint}
 |d-e|^2 w_h(d)>D_0q
 \quad\Longrightarrow\quad
 \cut(d,h;R)\cap\cut(e,h';R)=\varnothing
\end{equation}
for every $1\le h'\le m$ and $d,e\in I$.

Indeed $w_h(d)\le C(h+1)$ and the diameter of $I$ is fixed, so
the premise forces $h\ge q(n_0+1)$ if $D_0$ is large enough.
At any intersection of depth $s$, set $n=s\wedge m$ and let $f$
be the one of $d,e$ with larger $w_n$. Put $l=\lfloor n/q\rfloor$.
Then $n\ge h$, $l\ge n_0$ and
\[
 |v(d)-v(e)|\le 2R w_n(f)/n
   \le 2RK(l/n)^\kappa w_l(f)/l
   \le a_0 w_l(f)/l .
\]
Apply \eqref{eq:near} centered at $f$. We get
$|d-e|^2\le K^2/w_l(f)$ and $w_l(d)\le K w_l(f)$.
Since $n/l\le2q$, \eqref{eq:scales} implies
$|d-e|^2 w_h(d)\le 2K^4 q$. This contradicts the premise for
$D_0>2K^4$.

\section{A uniform tail on finite grids}\label{s:band}

\subsection{Grouping the slopes}
Let $p$ be a sufficiently large positive integer. We will treat the
age windows $[2m,4m)$ for $m=2^j$, $1\le j\le p$. It suffices to
prove the estimate for grids of mesh at most $c'2^{-p}$, since any
grid can be refined to such a grid. If necessary first adjoin the
endpoints of $I$.

Fix $m$ and put a grid cell with left endpoint $r$ in the band $u$
when $u\le A_m(r)<2u$, where $u$ runs through powers of two starting
at one. By \eqref{eq:scales} there are at most $C(p+1)$ bands.
In each band partition $I$ into bins of length $c_*/(4u)$, with
a possibly shorter final bin, assigning boundary points consistently.
Use the left endpoint of each cell to determine its bin. For a
nonempty bin $i$ choose $d_i$ equal to its smallest assigned left
endpoint and let $\mathcal J_i$ be its cells. Write
\[
 X_i=X_m(\mathcal J_i),\qquad E_i=\{X_i>0\}.
\]
We keep the original integer indices of the bins. Since
$u\le C\sqrt{m+1}$, the mesh restriction ensures that both endpoints
of each cell in bin $i$ are within $c_*/A_m(d_i)$ of $d_i$.
The total number $n$ of bins in one band is at most $\exp(2p)$
for large $p$. For nonempty bins with $i-i'=j\ge2$,
\begin{equation}\label{eq:separation}
 d_i-d_{i'}\ge c_*j/(8u),\qquad
 u^2\le w_m(d_i)<4u^2 .
\end{equation}
No regularity of the dependence of $A_m$ on slope was used here.

\subsection{The cost of a separated sequence}
Let $z\ge1$, $R=C_0z$, and choose $q$ as in \eqref{eq:disjoint}.
Let $g_0\ge2$ be an integer with $g_0^2\ge Cq$ for a sufficiently
large fixed $C$. Consider prescribed nonempty bins
\[
 i_0<i_1<\cdots<i_b,\qquad j_l=i_l-i_{l-1}\ge g_0 .
\]
We take $m\ge\max(n_0,2)$ for this argument. For $l=1,\ldots,b$
put $\Delta_l=d_{i_l}-d_{i_{l-1}}$ and choose the first positive
integer $h_l\le m$ such that
\[
 \Delta_l^2 w_{h_l}(d_{i_l})>D_0q .
\]
Existence follows from \eqref{eq:separation}. The bound on $w_1$
allows us to take $D_0$ large enough that $h_l>1$. Minimality and
$w_{h_l}\le4w_{h_l-1}$ now give
\begin{equation}\label{eq:cutcost}
 \frac{w_{h_l}(d_{i_l})}{w_m(d_{i_l})}
 \le \frac{4D_0q}{\Delta_l^2 w_m(d_{i_l})}\le Cq/j_l^2.
\end{equation}
By \eqref{eq:disjoint}, the tubes for $l=1,\ldots,b$ are pairwise
disjoint. Indeed the distance to any earlier center is at least
the distance to the immediate predecessor. We have charged no
probability for $i_0$.

For each of these $b$ tubes form an array by retaining the original
weights inside it and filling its complement with a fresh independent
array, using a separate fresh array for each tube. These arrays are
mutually independent and each has the original law. This can be
checked on finite cylinders. Retained coordinates are disjoint and
the remaining coordinates come from mutually independent copies.
All the tubes were chosen before seeing the array.

Denote the new arrays by $U^l$ and the events in
Lemma~\ref{lem:transfer} by $D_l,G_l$. For this fixed deterministic
sequence of indices the lemma gives
\[
 \bigcap_{l=0}^b\{U\in E_{i_l}\}
 \subseteq\bigcap_{l=1}^b\{U^l\in G_l\}\ \cup\
 \bigcup_{l=1}^b\big(\{U\in D_l\}\cup\{U^l\in D_l\}\big).
\]
Independence in the first intersection, the union bound, \eqref{eq:cost}, and \eqref{eq:cutcost} give
\begin{equation}\label{eq:chain}
 \pr\left(\bigcap_{l=0}^b E_{i_l}\right)
 \le \prod_{l=1}^b\frac{K_z}{j_l^2}+b\eta_z,\qquad
 K_z=Czq,\quad \eta_z=Cm^2\exp(-c\sqrt z).
\end{equation}
The hits $E_i$ in the original environment have not been factored.

If at least $(b+1)g_0$ bins are hit, a greedy choice of the leftmost
available hit, followed by deletion of fewer than $g_0$ subsequent
positions, produces a sequence as above. For each chosen position,
summing over possible successors costs at most
$K_z\sum_{j\ge g_0}j^{-2}\le 2K_z/g_0$. Summing
\eqref{eq:chain} gives
\begin{equation}\label{eq:many}
 \pr\{\card\{i:X_i>0\}\ge(b+1)g_0\}
 \le n(2K_z/g_0)^b+n^{b+1}b\eta_z .
\end{equation}

\subsection{Choosing the parameters}
Take $a=\lceil 7/\kappa\rceil$ and set
\[
 b=2p,\qquad z=\ell=(p+1)^6,\qquad q=(p+1)^a,\qquad
 g_0=(p+1)^{a+7}.
\]
For large $p$ these choices meet all the preceding conditions.
The first term on the right of \eqref{eq:many} is at most
$\exp(2p)(C/(p+1))^{2p}$. The second is at most
$\exp(Cp^2-c(p+1)^3)$, since $m\le2^p$. Meanwhile
Lemma~\ref{lem:smallcell} bounds the probability that any one
$X_i$ reaches $\ell^{20}$ by $C\exp(2p-c(p+1)^3)$ after union over
the bins of a band. Off these exceptional events the band's
contribution is bounded by
\[
 (b+1)g_0\ell^{20}\le C(p+1)^{a+128}.
\]
There are at most $Cp(p+1)$ choices of window and band. Windows
with $m<n_0$ contribute only a bounded number of changes. In fact,
for each age $k$ the terminal at zero has only $k+1$ possible
birth sites, and a site can give a birth to at most one cell.
In particular ages $0,1,2,3$ contribute at most ten.

Finally the probability that any cell receives a birth of age at
least $2^{p+2}$ is bounded by
\[
 \sum_{k\ge2^{p+2}}\sum_{[r,s]\text{ cell}}p_k(r,s)
 \le C_I 2^{-p/4}
\]
by \eqref{eq:birthglobal}. By Lemma~\ref{lem:identity} each change
is accounted for almost surely. Summing all contributions, and using
a larger constant for the threshold, proves the following estimate.

\begin{proposition}\label{prop:grid}
There exist $D,C,c>0$ and a finite positive integer $r_*$ such that,
uniformly in all finite grids in $I$ and all sufficiently large $p$,
\begin{equation}\label{eq:grid}
 \pr\{X(\mathcal D)\ge D(p+1)^{r_*}\}\le C\exp(-cp).
\end{equation}
One may take $r_*=a+130$ with the constants above.
\end{proposition}

\section{Completion of the proof}\label{s:finish}
\begin{proof}[Proof of Theorem~\ref{th:main}]
For $t$ large choose $p=\lfloor(t/D)^{1/r_*}\rfloor-1$ in
\eqref{eq:grid}. This gives a bound of the form \eqref{eq:tail}
with $\beta=1/r_*$ for the change count on any finite grid. Increase
the prefactor to cover smaller $t$. Translation gives the same
constants for every site. Pass to the nested grids of
Section~\ref{s:versions}. The counts are eventually the actual jump
count almost surely, and the deterministic left endpoint is almost
surely continuous. This proves \eqref{eq:tail}.

It remains to construct the fields for arbitrary pairs. Write
$x^\pm=\max(\pm x,0)$ for real $x$ in the next display only.
By additivity and \eqref{eq:recov}, for every deterministic slope
we have almost surely
\begin{align}
 \Bsl_d(y,y+e_1)&=\omega_y+\bigl(J_{y+e_2}(d)\bigr)^+,\nonumber\\
 \Bsl_d(y,y+e_2)&=\omega_y+\bigl(J_{y+e_2}(d)\bigr)^- .
 \label{eq:edges}
\end{align}
Indeed their difference is $\Bsl_d(y+e_2,y+e_1)$ and their
minimum is $\omega_y$. Take these identities simultaneously at
rational slopes and extend by the right limits \eqref{eq:right}.
For $x,y$ sum the resulting edge increments along fixed directed
paths from $x$ and $y$ to $x\vee y$, and subtract the second sum
from the first. This signed sum is independent of the chosen paths, first by
the identities at rational slopes, then by right continuity.
Left limits give the analogous statement for the left version.
The field $\Bsl^+$ so constructed is jointly measurable, has
the cocycle and recovery properties, and realizes $J^+$ on the
designated spatial edges. Equation~\eqref{eq:update} holds
simultaneously in slope by passage to right limits.

At each deterministic $d$ the finitely many increments for any pair
agree with the actual ones and are continuous almost surely. Intersect
over all pairs at this $d$. This gives \eqref{eq:limit}, including
its quantifier over sequences. For the direction version use instead
the left limits in slope and compose with $v\mapsto g'(v)$.
This gives right continuity in direction and the same assertion
at each fixed $v$.

For measurability, set the processes to zero outside the common
measurable event of the construction. For any resulting right-continuous
step function $f$ of either parameter, take nested deterministic
grids $D_n$ containing the endpoints of $[a,b]$ with dense union.
Writing $r\sim_n s$ for consecutive grid points in increasing order,
\[
 N(f;[a,b])=\ind_{\{f(a-)\ne f(a)\}}+
    \lim_n\sum_{r\sim_n s}\ind_{\{f(r)\ne f(s)\}} .
\]
The left limit is taken along a fixed sequence. Refinement cannot
decrease the sum, and eventually every jump in $(a,b]$ is seen
separately, even when signed sums change in opposite directions.
For $a=b$ the sum is empty. This proves measurability for every
pair, including after cancellation.

For a fixed pair, every discontinuity belongs to the union of the
jump sets of the finitely many spatial increments used in
\eqref{eq:edges}. The left and right slope versions have the same
jump locations. The decreasing homeomorphism carries a compact
direction interval onto a compact slope interval, reversing the
endpoints. If $L\ge1$ increments are used, a total count at least
$t$ forces some increment to have count at least $t/L$. A union
bound proves both pair estimates, also allowing cancellation of
jumps. The case $x=y$ is immediate. For $q>0$ integrate the bound
against $qt^{q-1}\,dt$ on $(0,\infty)$. The zeroth moment is one.
\end{proof}

\section{Counting on short intervals and long segments}\label{s:spatial}

The jump mass identity \eqref{eq:mass} weights each jump by its
size. Counting each jump once leads to a different intensity.
We first bound it on small sets, then let the number of spatial
steps grow.

\subsection{The unweighted intensity}
\begin{proposition}\label{th:short}
Fix a compact slope interval $I$ and let
$\nu(E)=\ex N(J_x^+;E)$ for Borel $E\subset I$. This finite measure
is independent of $x$. For intervals $Q\subset I$ and Borel
$E\subset I$,
\[
 \nu(Q)\le C_I |Q|^{1/3},\qquad \nu(E)\le C_I |E|^{1/5}.
\]
Consequently $\nu$ is equivalent to Lebesgue measure on $I$ and its
density belongs to weak $L^{5/4}(I)$. On compact interior direction
intervals the expected count in an interval of length $h$ is
$O(h^{1/6})$. Both interval bounds hold for each fixed pair with
constants allowed to depend on the pair.
\end{proposition}
\begin{proof}
Interval counts are measurable by Section~\ref{s:versions}. On the
common event of local finiteness these are counts of a finite set
in $I$, and we assign the empty set on its complement. The monotone
class theorem gives measurability for Borel sets. Stationarity gives
the assertion about $x$.

At a single vertex consider the probability that the parent switches
between slopes $r<s$. At $(0,0)$ the comparison is the sign of
$u^d_{-1}(0)$. By \eqref{eq:update} write this increment as
\[
 U_{-1,0}-U_{-1,-1}+T_d .
\]
Here $T_d$ is the difference of two maxima of heights on layer $-2$.
The common reference cancels, so it is measurable in layers up to
$-2$. The independent difference of uniforms has density bounded by
one. Order gives $T_s-T_r\ge0$ and its expectation is $s-r$.
Conditioning on the older layers proves
\begin{equation}\label{eq:birthsmall}
 p_k(r,s)\le p_0(r,s)\le s-r .
\end{equation}

Take cells with disjoint interiors contained in a single interval
of length $\delta\le1$. For $k\ge2$ retain the radii in the last
paragraph of the proof of Proposition~\ref{prop:birth}.
Every center lies in this interval and every radius is at most
$C k^{-1/4}$ by \eqref{eq:scales}. The disjoint intervals of
quarter radius therefore give a sum of selected radii at most
$C(\delta+k^{-1/4})$. With \eqref{eq:birthsmall} this gives
\[
 \sum_j p_k(r_j,s_j)\le
 \min\{\delta,C(\delta k^{-5/4}+k^{-3/2})\}.
\]
For $\delta>0$ split the sum over ages at
$M=\max(2,\lceil\delta^{-2/3}\rceil)$, using \eqref{eq:birthsmall} before
$M$ and the second bound thereafter. Equations~\eqref{eq:identity}
and \eqref{eq:right} and monotone convergence along refining grids
give
\[
 \nu(Q)\le C(M\delta+\delta M^{-1/4}+M^{-1/2})\le C'\delta^{1/3}.
\]
Fixed endpoints contribute zero. This also treats $\delta=0$.

For a finite union of intervals with disjoint interiors and total
length $\delta\in(0,1]$, refine grids inside all intervals together.
Use $\min\{\delta,C_I(k+1)^{-5/4}\}$ by \eqref{eq:birthglobal}
and \eqref{eq:birthsmall}, and split at
$\lceil\delta^{-4/5}\rceil$. This gives the second bound by summing
the two tails. For lengths greater than one use finiteness of
$\nu(I)$. Increasing finite unions and outer regularity of Lebesgue
measure extend the bound to Borel sets. If $f$ is the density then
$t|\{f>t\}|\le C_I|\{f>t\}|^{1/5}$, giving the asserted weak
integrability. Conversely \eqref{eq:mass} identifies the expected
weighted measure on all Borel sets by uniqueness. It vanishes
wherever the expected count vanishes.

For two directions at distance $h$ choose
$n=\lfloor c_0 h^{-2}\rfloor$ with $c_0>0$ sufficiently small.
Since $w_n\ge c\sqrt n$, for small $h$ we have
$h\le a_0 w_n/n$, so \eqref{eq:near} bounds the slope difference
by $C n^{-1/4}\le C'h^{1/2}$. Apply the interval estimate in
slope. For larger $h$ use the entire compact interval. Finally
\eqref{eq:edges} gives the pair bounds by a finite sum.
\end{proof}

\subsection{Long spatial increments}
Use the right version in slope and set, for $t,i\in\Z$ and $L\ge1$,
\[
 X_L(d)=H^d_t(i+L)-H^d_t(i)
       =\Bsl_d^+(-\sigma(t,i+L),-\sigma(t,i)).
\]
Write $N_L[a,b]=N(X_L;[a,b])$, suppressing the translate.

\begin{theorem}\label{th:long}
For each compact slope interval $I$ there is $K>0$ such that, for
$[a,b]\subset I$, $r\ge1$ and integers $L,n\ge1$ with
$Krn\le(b-a)\sqrt L$, uniformly in the translate,
\begin{equation}\label{eq:lower}
 \ex N_L[a,b]\ge n(1-2\ee^{-r}),\qquad
 \pr\{N_L[a,b]<n/2\}\le4\ee^{-r}.
\end{equation}
In particular $\ex N_L[a,b]\ge c_I(b-a)\sqrt L$ when
$(b-a)\sqrt L\ge C_I$. Almost surely, for all $t,i$ and all real
$a<b$ in $I$, eventually as $L\to\infty$,
\begin{equation}\label{eq:long}
 N_L[a,b]\ge \frac{c_I(b-a)\sqrt L}{\log\log(L+\ee^{\ee})}.
\end{equation}
The starting length may depend on the sample, the translate and the
interval. Almost surely the union of the jump slopes of $J_x^+$ over
all $x$ is countable and dense in $\R$.
\end{theorem}
\begin{proof}
By Lemmas~\ref{lem:stat} and~\ref{lem:stationary-agreement},
$\|X_L(d)-dL\|_r\le Cr\sqrt L$ at every deterministic $d\in I$.
Set $K=2\ee C$. Divide $[a,b]$ into $n$ equal cells. If the values
at the ends of a cell agree, at least one of the two absolute
centered deviations is at least $(b-a)L/(2n)\ge\ee Cr\sqrt L$.
By Markov's inequality the expected number $D$ of such cells is at
most $2n\ee^{-r}$. Every other cell contains a jump when counted
open on the left and closed on the right. Thus $N_L[a,b]\ge n-D$.
Take expectations and apply Markov's inequality to $D$ at $n/2$
to get \eqref{eq:lower}. This uses no independence of cells.
For the bound on the mean take $r=4$ and
$n=\lfloor(b-a)\sqrt L/(4K)\rfloor$ when $(b-a)\sqrt L\ge8K$.

We use the nesting of jump sets to pass from powers of two to
all lengths. On the common event of the cocycle identities, extending
the segment adds a nondecreasing elementary increment. Both summands
have nonnegative jumps, so every jump of the shorter segment persists
in the longer one. Thus $N_L[a,b]$ is nondecreasing in $L$.

At $L=2^j$ take $r=2\log j$ and $n=\lfloor(b-a)\sqrt L/(Kr)\rfloor$
for large $j$. The quantity inside the floor eventually exceeds
two. By \eqref{eq:lower} the probability that the count is less
than $(b-a)\sqrt{2^j}/(8K\log(j+1))$ is at most $4j^{-2}$.
Apply the first Borel--Cantelli lemma and intersect over rational
endpoint pairs and integer translates. Each nondegenerate interval
$[a,b]\subset I$ contains a rational subinterval of length at least
$(b-a)/2$. Inclusion gives the simultaneous dyadic bound with
constant $1/(16K)$. For $2^j\le L<2^{j+1}$ and $j\ge8$ we have
$\sqrt L\le2\sqrt{2^j}$ and $j+1\le(\log(L+\ee^{\ee}))^2$.
Monotonicity in $L$ gives \eqref{eq:long} with $c_I=1/(64K)$.

Intersect these conclusions for $I=[-m,m]$, $m\ge1$. Every open
interval contains a closed nondegenerate subinterval and hence
a jump of some $X_L$. By telescoping, at least one of its $L$
elementary spatial increments jumps there. Countability follows
from local finiteness at each site and countability of the lattice.
\end{proof}

\subsection{A uniform upper bound in spatial length}
Summing the counts on the individual edges of a segment would give
a linear bound on the expectation. The saving comes from counting
each change by the first split seen from the right endpoint. We give
a finite-grid proof following the spatial argument of
\cite[Sec.~7]{draft}. A dyadic covering of the backward times in the
transfer step keeps the error independent of the base length.

\begin{theorem}\label{th:upperL}
For every compact slope interval $I$ there exist $C,c,\beta>0$
such that, uniformly over intervals $Q\subset I$, translates and
integers $L\ge1$,
\begin{equation}\label{eq:upperL}
 \pr\{N_L(Q)\ge z(1+|Q|\sqrt L)\}\le C\exp(-cz^\beta),
          \qquad z\ge1 .
\end{equation}
Here $N_L(Q)=N(X_L;Q)$. In particular $\ex N_L(Q)\asymp |Q|\sqrt L$ if
$|Q|\sqrt L\ge C_I$, uniformly on $I$.
\end{theorem}
\begin{proof}
Take terminals $-L,0$ at time zero. Increase $n_0$ to cover
Lemma~\ref{b:near} on the enlarged compact slope interval. We may
take $Q$ closed since fixed endpoints carry no jumps almost surely.
Work first on an interval
$Q$ of length at most $\delta_0/\sqrt L$, with midpoint $d_0$,
where $\delta_0$ will be fixed small. Let $n$ be the first power
of two at least $\max(2,n_0)$ for which $A_n(d_0)\ge\sqrt L$.
By subadditivity and the uniform bound at the first admissible
scale, $A_n(d_0)\asymp\sqrt L$. By choosing $\delta_0$ small
and using \eqref{b:slope}, \eqref{b:vel} and \eqref{eq:scales},
\begin{equation}\label{eq:baseL}
 Q\subset\loc_{3n}(d_0),\qquad w_n(d)\asymp L\quad(d\in Q).
\end{equation}
For $m=2^j n$, $j\ge0$, \eqref{b:powers} implies
\begin{equation}\label{eq:factor}
 c2^{j\kappa/2}\le A_m(d)/\sqrt L\le C2^{j/2}\qquad(d\in Q).
\end{equation}
All constants below are uniform in $L$.

\smallskip\noindent
\emph{Assigning the age.}
Take a finite grid in $Q$. In a changed cell $[r,s]$ we have
$Z_0(-L)<Z_0(0)$ with $Z$ as in Section~\ref{s:intensity}.
Let $y$ be the rightmost strict increase in $(-L,0]$. It receives
a birth at some finite age $k$ almost surely by
Lemma~\ref{lem:identity}. The class of this birth contains $0$.
Indeed $Z_0(y)=Z_0(0)$ and the value of a birth class is distinct
from that of every other class in the construction truncated at
any depth greater than $k$. So the two paths from terminal $0$
coincide through depth $k$ and split at the next step. In
particular the age is determined by this one terminal. Put
\[
 \tau_{r,s}=\inf\{k\ge0:\ax_{k+1}^r(0)\ne\ax_{k+1}^s(0)\},
 \qquad \inf\varnothing=\infty .
\]
A cell is counted in the age block $[2m,4m)$ precisely when
$Z_0(-L)<Z_0(0)$ and $2m\le\tau_{r,s}<4m$. These are measurable
finite comparisons. The preceding argument identifies $\tau_{r,s}$
with the assigned age almost surely for a changed cell.

If $k<2n$ the two positions at depth $2n$ must differ. Rejoining
after the split would contradict finite uniqueness. These positions
are ordered in slope, so the number of cells of these ages is at
most the number of distinct positions at depth $2n$. This in turn
is at most the number of middle restrictions in $[-3n,0]$ for
terminal $0$. By \eqref{eq:baseL} and Proposition~\ref{prop:pack}
the probability that the count reaches $\ell^{20}$ is bounded by
$C\exp(-c\sqrt\ell)$.

\smallskip\noindent
\emph{Discarding very old changes.}
For $2m\le k<4m$ the expected number of cells assigned this exact
age is at most $L\sum_{[r,s]}p_k(r,s)$ by summing over the possible
receivers $y$. Group the cells as in Proposition~\ref{prop:birth}
at scale $m$, subdividing first if necessary. This subdivision is
used only to bound the survival probabilities. The selected centers
$d$ lie in $Q$, and their radii are comparable to $1/A_m(d)$.
By \eqref{eq:factor} they are at most $C/\sqrt L$. Disjointness
after division of the radii by four yields
$\sum_d\sqrt L/A_m(d)\le C$. Sum \eqref{eq:localbirth} over the
$2m$ possible ages and the groups. The expected number of changed
cells in this block of ages is at most
\begin{equation}\label{eq:oldL}
 C\sum_d L/A_m(d)^2\le C2^{-j\kappa/2}.
\end{equation}
Summing over $j>p$ costs at most $C\exp(-cp)$ in probability.
Already the sum over all $j\ge0$ and the bound on the younger
changes prove a constant upper bound for the mean on $Q$.

\smallskip\noindent
\emph{A transfer error uniform in the base length.}
For the remaining $0\le j\le p$ define $X_m(\mathcal J)$ and $E$
as in Section~\ref{s:localize}, now using the assigned age of a
change across $(-L,0]$. Lemma~\ref{lem:smallcell} holds without
alteration since every split is visible from terminal $0$. For
$n\le h\le m$ the transfer in Lemma~\ref{lem:transfer} holds with
\begin{equation}\label{eq:transferL}
 \pr(G)\le Cz w_h(d)/w_m(d),\qquad
 2\pr(D)\le C(1+j)\exp(-c\sqrt z).
\end{equation}
Here $d\in Q$ is the chosen center. Since $h\ge n$,
$L\le Cw_n(d)\le Cw_h(d)$. The exceptional event is a countable
union of failures at deterministic dyadic durations together with
the null exceptions of Lemma~\ref{lem:transfer}. We detail the two
changes needed to prove the assertion.

First, at time zero use the terminals $-L,0$. At depth $h$, the
bound on the displacement about the characteristic at each outer
slope follows from Proposition~\ref{prop:visitor} on the entire
$h$-slab with a window containing the terminal. The starting offset
$L$ is absorbed in $Cw_h(d)$ by \eqref{eq:baseL}. At the two test
sites of $I_h$ on layer $-h$ one needs a bound for all further
depths $l$. Use Proposition~\ref{prop:visitor} at each outer slope
$e$, for durations $H=2^a h$, $a=0,1,\ldots$, with parameter
$z\max(1,H/m)^\kappa$. The sum of the failure probabilities is at
most $C(1+j)\exp(-c\sqrt z)$ since there are at most $1+j$ durations
up to $m$ and the remaining exponents grow geometrically.
The diameter estimate over a full slab controls every prefix
backward from its terminal. For $l\le h$ it costs $Czw_h(d)$.
For $l>h$ take the least $H\ge l$, so $H<2l$. The displacement
error at speed $v(e)$ is at most
\[
 Cz\max(1,l/m)^\kappa w_l(e)\le C'z F_d(l)
\]
by \eqref{eq:scales} and \eqref{eq:outer}. The speed change costs
at most $CF_d(l)$ as before. Hence all these traces stay inside
the prescribed region with a fixed enlargement of $C_0$.

Second, in the comparison at the cut use the $r$-trace from $-L$
to define $i_0$, and the common trace from zero to define $i_1$.
We have $Z_{-h}(i_0)\le Z_0(-L)<Z_0(0)=Z_{-h}(i_1)$.
The leftmost member of the birth class containing $i_1$ is
therefore strictly to the right of $i_0$. The agreement argument
transfers a receipt at a single spatial edge at depth $h$, with
age $k-h$. Exactly the same union over sites and ages as in
Lemma~\ref{lem:transfer} gives the first bound of \eqref{eq:transferL}.

\smallskip\noindent
\emph{Summation over bands.}
Repeat Section~\ref{s:band} on $Q$. One may first refine to mesh
at most $c'2^{-p}/\sqrt L$, since the total number of changes
can only increase. By \eqref{eq:factor} the nonempty dyadic bands
$u\le A_m<2u$ number at most $C(1+p)$ for each $j$, and there
are at most $C(1+u|Q|)\le C'2^{p/2}$ bins per band. In particular
the cells fit the prescribed slope windows, and \eqref{eq:separation}
holds. Use the first crossing of $\Delta_l^2 w_{h_l}>D_0 q$
as in \eqref{eq:cutcost}. We have
$\Delta_l^2 w_n(d_{i_l})\le C\delta_0^2$ by \eqref{eq:baseL}.
Increasing $D_0$ once ensures $h_l>n$ whenever a crossing is used,
so \eqref{eq:transferL} applies. Existence and the bound
$w_{h_l}/w_m\le Cq/j_l^2$ follow as before, including for a band
with empty intervening bins.

Thus \eqref{eq:many} holds with the bin count in place of its $n$
and $\eta_z=C(1+p)\exp(-c\sqrt z)$. Using the parameters in
Section~\ref{s:band} gives a total exceptional probability at most
$C\exp(-cp)$ and a bound $C(p+1)^{r_*}$ on the total count, including
the early ages. This follows by the same estimates since the number
of bins is at most $\exp(2p)$ and the exceptional cost per transfer
has only a factor $1+p$. The discarded ages were handled in
\eqref{eq:oldL}. Passing to the actual jumps as in
Section~\ref{s:finish} gives a stretched exponential tail on $Q$
and hence $\|N_L(Q)\|_r\le Cr^{r_*}$ for real $r\ge1$.

Finally cover any interval by at most $1+|Q|\sqrt L/\delta_0$
closed subintervals of the preceding length or shorter.
Minkowski's inequality yields
$\|N_L(Q)\|_r\le Cr^{r_*}(1+|Q|\sqrt L)$.
Apply Markov's inequality with $r$ proportional to $z^{1/r_*}$
for large $z$ to obtain \eqref{eq:upperL}. The mean comparison
follows from Theorem~\ref{th:long}.
\end{proof}

\section{Comparison with the conditional moment estimates}\label{s:compare}
The earlier notes \cite[Ths.~37--38]{notes} use the mean horizontal
increment $p$ as parameter. In our notation $p=b(d)+d$ and
$q=b(d)$, so $p'(d)=1-v(d)$ by Corollary~\ref{b:contact}.
This derivative is bounded above and away from zero on compact
slope intervals. Moreover $p$ ranges over $(1/2,\infty)$, by the
definition of $b$, continuity of $g$ at one and $g(1)=1/2$.
The first absolute moment assumption (MV76) of those notes can
thus be compared on the same compact intervals.

\begin{proposition}\label{prop:mv}
Uniformly on each compact slope interval and for $n\ge1$,
\[
 c\sqrt n\le\ex|\Bsl_d(0,ne_1)-pn|\le C\sqrt n .
\]
\end{proposition}
\begin{proof}
The upper bound is Lemma~\ref{lem:stat}. Write
$C_d(x,y)=\Bsl_d(x,y)-(p,q)\cdot(y-x)$ and take the preferred
displacement $c_n$ of Appendix~\ref{app:strip}. Put
$a=(c_n,n-c_n)$ and $k=n-c_n$. By Lemmas~\ref{a:comparison}
and~\ref{b:power}, $|c_n-nv(d)|\le CW_n=o(n)$ uniformly.
Thus $k\asymp n$ for large $n$. Recovery and additivity give
$C_d(0,a)\ge G(0,a)-pc_n-qk$. By reversal the lower bound has the
law of $K_n(c_n)$. Centering therefore yields
\[
 \ex|C_d(0,a)|=2\ex[C_d(0,a)^-]\le 2 A_n=o(\sqrt n)
\]
by the choice of $c_n$ and \eqref{eq:scales}. On the other hand
$X=C_d(a,ne_1)$ is a centered spatial increment of length $k$.
Lemma~\ref{lem:insert} and \eqref{a:profile} give
$\|X\|_2^2\ge c(k-1)$ and $\|X\|_4\le C\sqrt k$. Thus
$\|X\|_1\ge\|X\|_2^3/\|X\|_4^2\ge c'\sqrt n$ for large $n$.
The reverse triangle inequality proves the lower bound. For the
remaining $n$, condition on all weights except $\omega_0$. The
departure convention leaves $\omega_0$ plus a fixed offset in the
limiting difference, and $\inf_s\ex|\omega_0+s|=1/4$.
\end{proof}

This verifies the numerical hypothesis with exponent $1/2$.
Under that hypothesis Theorem 38 of the unverified notes claims,
for jumps
of a horizontal increment of length $k$ on a mean interval $Q$,
an $L^r$ bound $C_r(1+|Q|\sqrt k)$ for each finite $r\ge1$.
Reflection handles vertical edges and finite sums handle fixed
pairs. This comparison explains the substantial overlap with the
earlier analysis. The bound there has additional information about
spatial length, but leaves the growth of $C_r$ unspecified.
Here \eqref{eq:tail} gives $\|N\|_r\le C r^{1/\beta}$
at a fixed pair by integration. Our proof of \eqref{eq:tail}
does not invoke the conditional theorems.

\section{Formal proof and provenance}\label{s:formal}

The accompanying source archive \cite{formal} contains a Lean proof
whose main declaration is
\begin{center}
\code{KpzJumpAudit.FiniteLPP.uniform\_jump\_theorem}.
\end{center}
The statement begins by producing a family on the product law of
uniform weights. Its initial data are measurable fields and their
directional limits. The final declaration takes no scale, packing,
measurability, birth-count or process hypothesis from the caller.
The formal development proves its finite-scale estimates internally.
The appendices supply a written argument independent of the software.
They use some different intermediate estimates, notably the direct
deduction of \eqref{eq:adj} from the middle-path count.

\subsection{Correspondence with the proof}
For the direction coordinate, the formal proof uses
$-g'(v)$ as an increasing real parameter. The field called
\code{directionRight} then evaluates the left slope convention at
$g'(v)$. In particular the two monotone changes of coordinates do
not impose simultaneous equality of the two versions at a random
jump. The formal local step property records four assertions. On a
compact interval the image and the discontinuity set are finite.
Each point has a right neighborhood on which the value at the point
persists, and a left neighborhood of constancy, possibly with a
different value.

The extra source file \code{AnnalsCheck.lean} accompanying this
article derives a direct reading of Corollary~\ref{cor:jump} in its
process formulation. For $f(v)=B^{v,+}(x,y)$, it checks on one event
of probability one that, for all $x,y$ and all interior $v$,
\[
 \text{some neighborhood }V\text{ of }v\text{ satisfies }
      V\cap\disc f\subseteq\{v\}.
\]
To see this, take a compact interval with $v$ in its interior and
remove the finite set of discontinuities other than $v$.
The check imports the main theorem and retains joint measurability
and the deterministic-direction limit in its conclusion. The
identification with the terminology of signed Busemann measures
in \cite{geometry} is the short argument in Section~\ref{s:intro}.

Table~\ref{tab:lean} uses file stems relative to the supplement's
\code{Lean} directory. The names identify where to check both the
quantifiers and the transition from abstract estimates to the uniform
array.

\begin{table}[tb]
\centering
\caption{Entry points in the formal proof of the local jump theorem.}
\label{tab:lean}
\small
\renewcommand{\arraystretch}{1.09}
\begin{tabular}{@{}p{.385\linewidth}@{\hspace{.03\linewidth}}l@{}}
\hline
\strut Argument & Source files\\
\hline
\strut Contact and profiles & \code{JumpUniformStrictShape}\\
 & \code{JumpUniformStationaryProfile}\\[2pt]
Height and width & \code{JumpScaleDef}, \code{JumpWidth}\\
 & \code{JumpUniformCompactAllLossStrip}\\
 & \code{JumpUniformScaleTimeShared}\\
 & \code{JumpTubeScales}\\
 & \code{JumpUniformSharedScaleBundle}\\[2pt]
Ancestry & \code{JumpUniformAncestorSurvival}\\
 & \code{JumpStationaryAncestorBridge}\\[2pt]
Visiting paths & \code{JumpUniformCharacteristicVisitor}\\[2pt]
Section~\ref{s:joint}, joint counts & \code{JumpVisitorTraceCount}\\
 & \code{JumpJointPackingTransfer}\\
 & \code{JumpJointPackingTail}\\
 & \code{JumpTubeAgeTailJoint}\\[2pt]
Separation identity & \code{JumpUniformSeparationIdentity}\\
Section~\ref{s:birth}, births & \code{JumpActualSplitEncoding}\\
 & \code{JumpBirthVisitorCount}\\
 & \code{JumpUniformBirthBound}\\[2pt]
Section~\ref{s:localize}, transfer & \code{JumpTubeAgreement}\\
 & \code{JumpTubeLocalize}\\[2pt]
Section~\ref{s:band}, grid tail & \code{JumpTubeCutoff}\\
 & \code{JumpTubeIndependentProxy}\\
 & \code{JumpTubeBandBudget}\\[2pt]
Actual counts & \code{JumpUniformJumpCount}\\
Main result & \code{JumpUniformTheorem}\\
\hline
\end{tabular}
\end{table}

The additional file \code{TheoremAudit} checks the spatial convention
$H_t(i)-H_t(i-1)$ used here by shifting the formal profile index.

\subsection{Reproduction and limits of the check}
We used Lean~4.36.0 with a fixed Mathlib revision and
the historical KPZ repository identified in \cite{history}. The
archive records the revisions, source digests and dependency order.
Two clean builds ran on the same machine, including one from the
distribution archive. Each rebuilt 937 project modules. Both audit
entries were checked in each build, one separately in the first
build. A fresh \code{leanchecker} replay of the main module's
import closure covered 916 project modules. The axiom query for the
main theorem reports \code{propext}, \code{Classical.choice} and
\code{Quot.sound}. The corollary in \code{AnnalsCheck.lean} was
checked against both clean object directories with identical output,
including the same three axioms.

For Theorem~\ref{th:long} the extension begins with the centered
moments in \code{SpatialLemmas}. The count of changed cells in
\code{SpatialGrid} leads to \eqref{eq:lower} in \code{SpatialLower}. The files
\code{SpatialAsymptotic} and \code{SpatialDensity} give an
eventual lower bound with divisor $\log(L+1)$, the identity
with the height difference even at random jumps, and countability
and density of the union of the elementary jump slopes.
The sharper estimate \eqref{eq:long} follows in
\code{SpatialDyadic} from monotonicity of the jump sets. \code{SpatialAudit} prints the declarations.
The eight extension modules including \code{AnnalsCheck} and the
audit were freshly compiled and replayed with \code{leanchecker}
against each of the two builds, treating the corresponding imports
as given. Twenty-four declaration queries, including the main theorem,
give exactly the three axioms just listed.
Propositions~\ref{th:short} and~\ref{prop:mv} and the upper
bound in Theorem~\ref{th:upperL} are paper arguments.
The Lean checks concern the stated results, and do not certify
every intermediate calculation in the written proofs.

Interpreting the formal theorem as a
statement about the conventional Busemann process requires checking
the definitions, the orientation of the coordinates, and the order
of the almost-sure quantifiers. In particular the written proof uses
a finite family of slopes at a time before the countable extension.
A kernel replay gives no assessment of priority.

\appendix

\section{Passage scores in a strip}\label{app:strip}

We derive the strip and loss bounds used in Section~\ref{s:input}.
The argument first uses only the independent weights. The first
comparison of $A_T^2$ with $W_T$ uses the upper moment estimate for
a stationary profile. We state the reverse comparison and its
consequences separately to isolate the use of a lower variance bound.
Throughout this section $d$ ranges over a fixed compact interval.
A contact is any maximizer in the definition of $b(d)$. We allow a
whole interval of contacts. In a finite optimization we always
choose the first maximizer in a fixed ordering when a path is
required. This makes the choice measurable.

\subsection{Fixed endpoints}
Write $K_{s,t}(i,j)$ for the optimal score from $(s,i)$ to $(t,j)$,
with value $-\infty$ for an infeasible pair. In particular
$K_h(y)=K_{0,h}(0,y)$. Set $a_h(y)=-\ex K_h(y)$ and
\[
 \psi_d(x)=b(d)+dx-g(x),\qquad
 \ell_d(s)=\big|\{x\in[0,1]:\psi_d(x)\le s\}\big|,
\]
where $|\cdot|$ on intervals denotes length. The means of the raw
optimal arrival sums will be denoted by $f_h(y)$. On a prescribed
pair of endpoints the optimal arrival and departure sums differ
by at most one, so their normalized limits agree.

\begin{lemma}\label{a:shape}
The shape $g$ is concave and continuous on $[0,1]$, with
$g(0)=g(1)=1/2$, $g'(0+)=+\infty$, $g'(1-)=-\infty$, and
$\sup g<1$. For $h\ge1$ the sequence $a_h$ is convex and
\begin{equation}\label{a:mean}
 0\le a_h(y)-h\psi_d(y/h)
       \le \sqrt{h\log(h+1)/2}\qquad(0\le y\le h).
\end{equation}
There are $\delta,c>0$ such that with probability at least
$1-\exp(-ch)$ every $h$-step path from a specified start has raw
arrival sum at most $(1-\delta)h$. The same holds for a specified end.
\end{lemma}
\begin{proof}
If $i<i'$ and $j<j'$, paths from $i$ to $j'$ and from $i'$ to $j$
meet. Exchange their tails at a meeting to get
\[
 K_{s,t}(i,j)+K_{s,t}(i',j')
       \ge K_{s,t}(i,j')+K_{s,t}(i',j).
\]
The two paths together pay the same linear charge on both sides.
Take expectations with adjacent starts and adjacent ends to get
discrete concavity of $f_h$ and convexity of $a_h$.

On a rational ray $y/h$ the limit of $f_{mh}(my)/(mh)$ exists by
superadditivity. The definition agrees for different representations
of the ray by passing to common multiples. Concatenating in prescribed
rational proportions gives concavity on the rationals and hence a
continuous concave extension to the interior. Changing one arrival
layer changes an optimum by at most one. Revealing the independent
layers in order, each martingale difference has conditional range of
length at most one. Hoeffding's lemma then bounds the centered
exponential moment of any such optimum over $l$ layers by
$\exp(l\lambda^2/8)$.

Group paths for $(mh,my)$ by the displacements $y_1,\ldots,y_m$
on consecutive $h$-step blocks. The group optimum is a sum of
individual optima at prescribed sites, with mean
$\sum_i f_h(y_i)\le m f_h(y)$. The maximum over the at most
$(h+1)^m$ groups has expectation at most
\[
 m f_h(y)+m\log(h+1)/\lambda+mh\lambda/8,\qquad \lambda>0.
\]
Optimize, divide by $m$, and let $m$ tend to infinity. The constant
list gives the opposite inequality. This proves \eqref{a:mean}.

Each fixed path has mean raw sum $h/2$. The same exponential moment
argument over $\binom{h}{y}$ paths bounds $f_h(y)/h-1/2$ between
zero and $\sqrt{\log\binom{h}{y}/(2h)}$. Since
$\binom{h}{y}\le \exp(h[-x\log x-(1-x)\log(1-x)])$ for $x=y/h$
in the interior, the endpoint values follow. In particular
\eqref{a:mean} gives convergence of the normalized means along
arbitrary convergent sequences of velocities. The layer estimate
and a union bound over $h+1$ endpoints give almost sure convergence
uniformly over each layer.

For displacement one compare the paths that advance in the first
and last steps. Their common last arrival cancels in the difference
$D$, which is a sum of $h-1$ independent centered differences.
For $h\ge2$ we have $\ex D^2\ge ch$ and $\ex D^4\le Ch^2$ by
expansion. Thus
$\ex|D|\ge(\ex D^2)^{3/2}/(\ex D^4)^{1/2}\ge c\sqrt h$.
Taking the better path gains $\ex|D|/2$ in expectation. Hence
$g(1/h)-g(0)\ge c/\sqrt h$. Reflection gives the other endpoint.
All contacts for the compact set of slopes consequently lie in a
fixed compact subset of $(0,1)$. Finally, with $U$ uniform on $[0,1]$,
choose $\lambda>0$ large and then $\delta>0$ small so that
$2\exp(\lambda\delta)\ex\exp(-\lambda(1-U))<1$. Markov's inequality
and a union bound over $2^h$ paths prove the last assertion, hence
$\sup g\le1-\delta$.
\end{proof}

Choose $c_h$ to minimize $\ex[K_h(y)^-]$, taking the least minimizer,
and put $c_0=0$. Set $r=r_0$, $M=r^4$, and
$D_h=\{y:0\le y\le h,\ y\in\Z,\ a_h(y)\le M A_h\}$.
Thus $D_h$ is an integer interval of $W_h$ sites containing $c_h$.
Fix $T\ge1$ and abbreviate $A=A_T$, $W=W_T$, $q_*=c_T/T$.
A preferred path of length $h$ is an optimum with displacement $c_h$.
For $r\ge10$ we have
\begin{align}
 A_{n+m}&\le A_n+A_m,\qquad |c_h-q_*h|\le2W
                        &&(0\le h\le T),\label{a:preferred}\\
 a_T(y)&\ge (M-1)A\,|y-c_T|/W
                        &&(|y-c_T|\ge W,\ 0\le y\le T).\label{a:secant}
\end{align}
Indeed concatenate preferred displacements and bound the negative
part by the sum of the negative parts. Splitting each length up to
$n+m$ into lengths at most $n,m$ proves the first assertion.
Any sum of up to three preferred displacements with lengths totaling
$T$ lies in $D_T$. Compare the two decompositions with lengths
$(l,m,T-l-m)$ and $(l+m,T-l-m)$ to get
$|c_l+c_m-c_{l+m}|\le W$ when $l+m\le T$. If $l+m>T$, split
$m=(T-l)+(l+m-T)$ and use this bound twice. Thus
$f(h)=c_h-q_*h$ on residues modulo $T$ satisfies
$|f(l)+f(m)-f(l+m\bmod T)|\le2W$. Averaging over $m$ proves
\eqref{a:preferred}. For \eqref{a:secant} take the first site outside
$D_T$ from $c_T$ toward $y$. Its distance is at most $W$ and its
deficit exceeds $MA$, while $0\le a_T(c_T)\le A$. Extend this
secant of the convex sequence to $y$.

\subsection{From one probability to a lower tail}
Let $U_h^*(i)$ be the largest score over $h$ steps from a given
start $i$, and $V_h(j)$ the largest score to a given end $j$.
We suppress the initial time. Both means are nonpositive. For the
first, concatenate optimizing blocks of length $h$, each starting
at the last endpoint. For the second, work backwards, ending each
block at the new initial site. Only arrivals are charged, so even in
the latter construction the next block uses fresh layers. In either
case the expected free optimum over $mh$ steps dominates $m$ times
the one-block mean. By \eqref{a:mean} the prescribed scores have
nonpositive means. The exponential moment bound over $mh+1$ choices
therefore bounds the expected free optimum by
$\sqrt{mh\log(mh+1)/2}$. Divide by $m$ and take the limit. Comparison
with the preferred displacement bounds the expected negative part
by $A_h$. Consequently
\begin{equation}\label{a:free}
 \ex[(U_h^*(i))^+],\ \ex[V_h(j)^+]\le A_h,\qquad
 \ex[K_h(y)^-]\le (M+1)A_h\quad(y\in D_h).
\end{equation}

In what follows a witness for an event fixes enough coordinates to
force the event under arbitrary changes of the remaining coordinates.
For Borel events in a finite product of independent real coordinates,
the probability of occurrence with pairwise disjoint witnesses is at
most the product of the probabilities by \cite[Th.~6 and Cor.~7]{bkr}. Each use here
involves finitely many paths in a bounded space-time region. We also
use positive association for events all increasing or all decreasing.
This follows by induction over the coordinates, using the covariance
identity with an independent copy in one coordinate.

\begin{lemma}\label{a:lower}
For $0\le h\le T$, $0\le y\le h$, $u,z\ge0$ and $0<p\le1$,
\[
 \pr\{K_h(y)\ge-u\}\ge p
 \quad\Longrightarrow\quad
 \pr\{K_h(y)\le-z\}
 \le C\exp\left(-\frac{cz}{u/p+A/p^2}\right).
\]
The constants are independent of $r$.
\end{lemma}
\begin{proof}
The chance that any prefix from the given start, up to time $h$,
scores above $LA$ is at most $2/(L-2)$ for $L>2$. Stop at the first
such end time, choose a witness using the layers revealed so far
and append an optimum with preferred displacement over the remaining
length. Its conditional probability of scoring at least $-2A$ is at
least $1/2$. Now apply \eqref{a:free} to $U_h^*$. For suffixes to the
fixed end use $V_h$ and the backward stopping rule, which leaves the
starting layer of the suffix available for the prefix.

Take $L=2+8/p$. With probability at least $p/2$ a path between the
prescribed endpoints scores at least $-u$ and loses at most $u+2LA$
on every segment, by removing its prefix and suffix. Let
$s=u+C_0A/p$ be strictly larger than this loss and than the absolute
value of any one-step score. The event $G$ that some connecting path
has every segment score strictly above $-s$ has probability at least
$p/2$.

On the finite region between the endpoints let $D(v)$ be minus the
optimal score to $v$ from the fixed start. It starts at zero and
increases by at most $s$ along any step. If $D$ at the end is at
least $2ks$, then for each $0\le j<k$ and on each connecting path
take the first visit $b$ to $D\ge(2j+1)s$ and the last preceding
visit $a$ to $D\le2js$. All the arrivals of this segment lie in
\[
 \{v:2js<D(v)\le(2j+2)s\}.
\]
Optimality bounds its score by $D(a)-D(b)\le-s$. For each $j$ the
displayed coordinates witness $G^c$. Indeed, retain these segments
on all paths as chosen in the original array. Their scores are fixed
even if the potential changes elsewhere. The half-open bands are
disjoint. The disjoint-occurrence bound gives $(1-p/2)^k$ for the
probability of this terminal deficit. Take $k=\lfloor z/(2s)\rfloor$.
\end{proof}

\subsection{The strip bound}
For a speed $q$ let $\Delta_q(\pi)$ be the signed displacement in
the coordinate $i-qt$, and $\mathcal D_q(\pi)$ the range of that
coordinate along the path. For this subsection use $q=q_*$.

\begin{lemma}\label{a:strip}
For every sufficiently large fixed $r$ there are
$\alpha,c,C>0$ such that, in a slab of $T$ steps and for any interval
$I$ of length $W$ in moving coordinates,
\begin{equation}\label{a:stripbound}
 \pr\left\{\sup_\pi\left(\frac{S_d(\pi)}{A}
             +\alpha\frac{\mathcal D_{q_*}(\pi)}{W}\right)
                 \ge z\right\}\le C\exp(-cz),\qquad z\ge1.
\end{equation}
The supremum is over all segments in the slab with at least one
endpoint in $I$. Both endpoint times may vary.
\end{lemma}

\begin{proof}
Take the slab $[0,T]$. Until we fix $r$, all constants in the
probability estimates below are independent of it.

\smallskip\noindent
\emph{A full path from several starts.}
For $W$ consecutive sites $J$ and $z\ge4(M+1)$,
\begin{equation}\label{a:bin}
 \pr\{\max_{i\in J} U_T^*(i)\ge zA\}\le 8/z.
\end{equation}
Choose $x$ with $x+D_T=J$. If the event occurs, select a path
using only the given slab. In a preceding independent slab of length
$T$ attach $x$ to the selected start. By \eqref{a:free} the
conditional expected negative part of the attachment is at most
$(M+1)A$. With conditional probability at least $1/2$ the combined
score is at least $zA/2$. Apply Markov's inequality to the positive
part of $U_{2T}^*(x)$, whose mean is bounded by $2A$.

\smallskip\noindent
\emph{A rare event in one cell.}
Put $Q=r^2$, $R=8QW$ and $\lambda=r^5$.
Partition the moving line into half-open cells of length $R$. Test
a given cell for a segment starting there that satisfies either
\begin{equation}\label{a:test}
 S_d(\pi)\ge\lambda A
 \quad\text{or}\quad
 |\Delta_{q_*}(\pi)|\ge R,\quad S_d(\pi)\ge-\lambda A .
\end{equation}
We claim that the probability of a positive test is at most $C/r$.

First pass to full paths. Stop at the earliest possible end of a
witness and append a preferred path to time $T$. It loses at most
$2A$ with conditional probability at least $1/2$, and changes the
moving displacement by at most $2W$ by \eqref{a:preferred}. Thus
we can bound the test probability by twice the probability that
some suffix from the cell to time $T$ meets the thresholds relaxed
by $2A$ in score and $2W$ in distance. For this latter event start
afresh from time $T$ and stop at the latest possible start $s$ of
such a suffix. The stopping decision and a suffix witness at $s$
use only layers strictly above $s$. Prepend a preferred path of
length $s$ ending at its start. It has the same two bounds as the
first attachment. The two extensions together cost a factor of four in probability.
We need only consider full
paths starting in the cell enlarged by $2W$ at both ends, with
thresholds relaxed by $4A$ and $4W$. This second stopping argument
uses the enlarged suffix event alone.

By \eqref{a:bin}, outside an event of probability at most $CQ/\lambda$,
every full path from the enlarged cell scores at most $\lambda A/2$.
Here $\lambda/2\ge4(M+1)$ and the cell requires $O(Q)$ bins.
This excludes the first alternative since $\lambda-4>\lambda/2$.
For a rightward displacement in the second alternative, round the
start $i$ up to $i_1$ on a fixed integer grid of mesh $QW$.
Only a bounded number of grid points arise. By Markov's inequality,
except with probability at most $C/\lambda$, each preferred path from them
scores at least $-\lambda A$. The long path ends at $j$ with
\[
 j\ge i+c_T+(8Q-4)W\ge i_1+c_T+4QW.
\]
It meets the preferred path from $i_1$ to $i_1+c_T$. Exchange
tails. The new path from $i$ scores at most $\lambda A/2$, so the
new path from $i_1$ to $j$ scores at least
$-(\lambda+4)A-\lambda A-\lambda A/2\ge-4\lambda A$.

Fix the grid point, put $y=c_T+4QW$, and let $p$ be the probability
of a path from $i_1$ to some $j\ge i_1+y$ scoring at least
$-4\lambda A$. We may suppose $p>0$ and hence $y\le T$. The
preferred path from $i_2=i_1+y-c_T$ to $i_1+y$ scores at least
$-2A$ with probability at least $1/2$. By positive association both
events occur with probability at least $p/2$. Remove the event
$U_T^*(i_2)>4A/p$, at cost at most $p/4$. Exchanging the tails
of the two meeting paths now gives
\[
 \pr\{K_T(y)\ge-(4\lambda+2+4/p)A\}\ge p/4 .
\]
Integrate Lemma~\ref{a:lower} and apply \eqref{a:secant} to obtain
\[
 4Q(M-1)\le a_T(y)/A\le C(\lambda/p+1/p^2).
\]
Thus $p\le C(\lambda/[Q(M-1)]+[Q(M-1)]^{-1/2})$. For leftward
motion round down, take $y=c_T-4QW$ and use $j\le i_1+y$ in both
exchanges. If $y<0$ this event is empty. Summing over the bounded
number of grid points and including both attachment costs gives
the claim, since $Q/\lambda= r^{-3}$ and
$\lambda/[Q(M-1)]\le 2/r$.

\smallskip\noindent
\emph{Successive pieces.}
Fix $r$ so large that every test has probability at most $10^{-12}$
and every one-step score is at most $\lambda A$. Start a segment
in $I$ and close a piece as soon as its score reaches $\lambda A$
or its absolute moving displacement reaches $R$. Restart there.
Each completed piece scores at most $2\lambda A$. Call it successful
if it meets \eqref{a:test}. Otherwise its score is below $-\lambda A$.
The unfinished piece scores at most $\lambda A$. Each piece stays
within $R+1$ of its own moving start.

For $l$ completed pieces the list of their starting cells has at most
$2\cdot 5^l$ possibilities, since consecutive cell indices differ
by at most two. For a fixed list and $k$ specified successes the
corresponding tests have disjoint witnesses, even when a cell recurs.
Each piece uses its own counted arrivals, which occupy disjoint
time layers. Thus the probability of some such path with at least
$l/4$ successes is at most
\[
 2\cdot5^l\,2^l\,10^{-12l/4}=2\cdot100^{-l}.
\]
No times have to be specified in this count. With fewer successes
the total score is at most $(1-l/4)\lambda A$, and in all cases
the diameter is at most $2(l+1)(R+1)$. With
$\alpha=\lambda/[16(8Q+1)]$, the expression in
\eqref{a:stripbound} is at most $(9-l)\lambda/8$ in the case
of fewer than $l/4$ successes and at most $3(l+1)\lambda$ in all cases.
For $z>3\lambda$ sum the geometric bound over $l\ge z/(3\lambda)-1$,
which gives the rate $\log(100)/(3\lambda)$.
Adjust the constant for smaller $z$. This proves the estimate for a
starting interval. The half-turn $(t,i)\mapsto(T-t,-i)$, with time
order reversed, preserves the range and the linear charge. Exchanging
the two endpoint weights changes the arrival sum by at most one.
This proves the terminal estimate and hence the lemma.
\end{proof}

\begin{lemma}\label{a:comparison}
For all $T\ge1$,
\[
 |Tx-c_T|\le CW(1+T\psi_d(x)/A)\quad(0\le x\le1),
 \qquad W\asymp T\ell_d(A/T).
\]
Lemma~\ref{a:strip} also holds with any contact $v$ in place of $q_*$
in both the interval condition and the diameter.
\end{lemma}
\begin{proof}
On layer $kT$ use the bins $kc_T+iW+[0,W)$, $i\in\Z$. Let
$X_{ij}^{(k)}$ be the maximum score from bin $i$ on this layer to
bin $j$ on the next cut, with value $-\infty$ for an empty maximum.
Every joining path has moving diameter at least $(|j-i|-1)W$.
Integrating \eqref{a:stripbound} gives, for fixed small
$\theta,\delta>0$,
\[
 \ex\exp(\theta X_{ij}^{(k)}/A)\le C\exp(-2\delta |j-i|).
\]
Indeed the positive part of the normalized score plus the diameter
penalty has a bounded exponential moment for small $\theta$.
For a prescribed sequence of bins the successive maxima use disjoint
arrival layers. Bound the exponential of the endpoint optimum by
summing products of exponentials over bin sequences, starting at
bin zero. Keep half the decay for the distance to the last bin and
sum the other half, at cost $\sum_{j\in\Z}\exp(-\delta |j|)$ per cut.
Since the final bin is $\lfloor(y-mc_T)/W\rfloor$, this gives
\[
 \ex\exp(\theta K_{mT}(y)/A)
       \le C_1^m\exp(-\delta |y-mc_T|/W).
\]
Apply Jensen's inequality, take logarithms, divide by $m$ and use
\eqref{a:mean} with $y=\lfloor mTx\rfloor$. The result is
$\delta |Tx-c_T|/W\le\log C_1+\theta T\psi_d(x)/A$.

In particular $T\ell_d(A/T)\le CW$. Conversely,
$y\in D_T$ implies $T\psi_d(y/T)\le MA$ by \eqref{a:mean}.
Contraction toward any contact by a factor $1/\lambda$, for
$\lambda\ge1$, takes the $\lambda s$ sublevel interval into the
$s$ sublevel interval by convexity. Hence
\begin{equation}\label{a:dilation}
 \ell_d(\lambda s)\le\lambda\ell_d(s),\qquad
 W\le1+MT\ell_d(A/T).
\end{equation}
The contacts lie uniformly in the interior, where $\psi_d$ has a
uniform local Lipschitz bound. Thus $\ell_d(s)\ge c\min(s,1)$ and
$A\ge1$ absorbs the extra lattice unit. Finally $|T v-c_T|\le CW$
at a contact. On translating time to begin at zero, changing speed
from $q_*$ to $v$ moves each coordinate by at most $CW$ during the
slab. Cover the enlarged interval by a bounded number of intervals
of length $W$ and absorb the additive diameter error in the constant.
\end{proof}

\subsection{Time and a common loss}

\begin{lemma}\label{a:time}
For $T\ge1$ we have $T\le C W_T A_T^2$.
\end{lemma}
\begin{proof}
Let $V=V_T(0)$ and let $\pi$ be a maximizing path. The preferred
displacement scores at least $-2A$ with probability at least $1/2$.
Apply Lemma~\ref{a:lower} there and Lemma~\ref{a:strip} at the
terminal. These give $\|V\|_2\le CA$ and
$\pr\{\mathcal D_{q_*}(\pi)>LW\}\le C\exp(-cL)$ by comparing $V$
with $-c_1 LA$ for small fixed $c_1>0$. Fix $L$ so large that with
probability at least $3/4$ the path stays in the deterministic tube
\[
 \mathcal T=\{(t,i):1\le t\le T,\ |i+q_*(T-t)|\le LW\}
\]
at every arrival. Let $\Sigma=\sum_{z\in\mathcal T}(U_z-1/2)$.
Resample $U_z$ alone by an independent $U'_z$, writing $V'$ for
the new optimum. Then
\[
 2\operatorname{Cov}(V,U_z)
       =\ex[(V'-V)(U'_z-U_z)]
       \ge \ex[\ind_{\{z\in\pi\}}\Phi(U_z)],
\]
where $\Phi(u)=\ex[(U'_z-u)_+^2]=(1-u)^3/3$ for $0\le u\le1$. The product is nonnegative by monotonicity.
If the original path uses $z$, an increase of its weight raises the
optimum by at least the increase. Condition on the original array
to get the lower bound.

For all sufficiently large $T$, with probability at least $1/2$
the path is in the tube and its raw sum is at most $(1-\delta)T$
by Lemma~\ref{a:shape}. On this event the sum of $\Phi$ over its
arrivals is at least $T\Phi(1-\delta)$ by convexity. Hence
\[
 cT\le 2\operatorname{Cov}(V,\Sigma)
          \le 2\|V\|_2\|\Sigma\|_2\le CA\sqrt{TW}.
\]
The remaining bounded times follow from $A,W\ge1$.
\end{proof}

\begin{lemma}\label{a:record}
Fix $a_*>0$. Suppose that $A$ is sufficiently large and
\begin{equation}\label{a:recordcond}
 \frac{W_h}{W}\ge a_*\left(\frac{A_h}{A}\right)^2
                      \qquad(1\le h\le T).
\end{equation}
There is a deterministic $1\le m_T\le T$ with the following
property. Specify at either end of an $m_T$-step slab an interval
of length $RW$, $R\ge0$. With probability at least
$\exp[-C(1+R)]$, every path across the slab with that endpoint
in the interval scores strictly below $-A/8$. The constant may
depend on $a_*$.
\end{lemma}
\begin{proof}
Take $t\le T$ attaining the maximum in \eqref{eq:defA}. Then
$A_t=A$ and $\ex K_t(y)^-\ge A-1\ge A/2$ for all feasible $y$.
There is a common $p_0>0$ such that
\begin{equation}\label{a:pairloss}
 \pr\{K_t(y)<-A/4\}\ge p_0.
\end{equation}
Indeed, if this probability is below $1/2$, Lemma~\ref{a:lower}
with $u=A/4$ and $p=1/2$ gives $\|K_t(y)^-\|_2\le CA$. The
expectation on the displayed event is at least $A/4$, so
Cauchy--Schwarz gives the claim.

Choose $\epsilon>0$ with $8\epsilon<1$ and
$32(M+1)\epsilon\le p_0/2$. Let $u$ be the first index with
$A_u\ge\epsilon A$. For large $A$ this gives $u\ge1$ and
$A_u\le2\epsilon A$ by subadditivity and the uniform bound on $A_1$.
If $t\le4u$ then $A_t\le4A_u<A$, so $m_T=t-2u>0$.

First prescribe two intervals $J,J'$ of $W_u$ sites at the ends of
the middle $m_T$ steps of a $t$-step slab. Choose fixed sites $x,y$
on the two outer layers such that $x+D_u=J$ and $y-D_u=J'$.
If any middle path is feasible then $(x,y)$ is feasible. On the
event that some such path scores at least $-A/8$, choose one
measurably from the middle layers and join it to $x,y$ by the
two outer optima. By \eqref{a:free} the conditional expected sum
of their negative parts is at most $2(M+1)A_u$. The conditional
chance that this sum exceeds $A/8$ is at most
$32(M+1)\epsilon$. Therefore \eqref{a:pairloss} bounds the
probability of the middle event by $1-p_0/2$. The same conclusion
is automatic if the two intervals cannot be joined.

Now prescribe just $W$ consecutive sites at one end. Center moving
coordinates of speed $q_*$ there. By Lemma~\ref{a:strip}, for
a sufficiently large fixed $L$, with probability at least $1/2$
all paths whose opposite endpoint is farther than $LW$ from this
center in moving coordinates score below $-A/8$. The estimate applies
to the middle portion of the $T$-step slab since the segment times
are free. Cover each of the two remaining endpoint ranges by
intervals of $W_u$ sites. Their number is bounded in terms of $L$,
$a_*$ and $\epsilon$ since $W_u\ge a_*\epsilon^2 W$.
All the loss events are decreasing in the same weights. Positive
association and the two-interval bound give a common positive
probability for their intersection, including the event for distant
endpoints. The argument works in either orientation. Cover an
interval of length $RW$ by at most $\lfloor R\rfloor+2$ intervals
of $W$ sites and use association once more. The event on the middle
slab uses only its own arrivals, so translation gives the assertion
at every prescribed initial time.
\end{proof}

\subsection{Stationary comparison}
For this comparison we use only the following properties of a
stationary field at one deterministic slope. Its initial profile
$F(i)=di+Z_i$ is used in the recursion \eqref{eq:update}, with
spatial differences independent of the future weights. Its height
differences have means
$\ex[H_h(j)-H_0(i)]=hb(d)+d(j-i)$, and, on each layer,
\begin{equation}\label{a:profile}
 \|H_h(i)-H_h(j)-d(i-j)\|_p\le Cp\sqrt{|i-j|}
                    \qquad(p\ge1).
\end{equation}
Here $H_0=F$. Neither a common realization over slopes nor
identification by directional limits is needed. For $k\ge1$,
\begin{equation}\label{a:osc}
 \left\|\max_{|i-j|\le k}|Z_i-Z_j|\right\|_p\le Cp\sqrt k .
\end{equation}
To see this, enlarge $k$ to the next power of two. On each side of
$j$ take the dyadic partitions, beginning with the whole interval.
For $p\ge4$ the largest absolute increment at level $l$ has norm
at most $Cp\sqrt k\,2^{-l(1/2-1/p)}$, by summing its $p$th moments
over the $2^l$ links. Every difference telescopes using at most one
link per level. Sum and use $p=4$ for smaller moments. The estimate
holds on any layer and gives an exponential tail in units of $\sqrt k$
by choosing the moment proportional to the desired deviation.

\begin{lemma}\label{a:confinement}
Suppose $\sqrt W\le C_0 A$. For $1\le h\le T$ and a terminal $j$,
write $i_0=j-c_h$ and set
\[
 J_j=\max_i\{K_{0,h}(i,j)+Z_i-Z_{i_0}\},\qquad V_j=V_h(j).
\]
For $z\ge1$, except on an event of probability at most
$C\exp(-c\sqrt z)$, we have $|J_j|+|V_j|\le CzA$ and every
optimizing path in either maximum has $\mathcal D_{q_*}\le CzW$.
The constants may depend on $C_0$.
\end{lemma}
\begin{proof}
For $l=1,2,4,\ldots$ use \eqref{a:osc} on $|i-i_0|\le lW$.
The chance that any difference there exceeds $(z+\delta l)A$ in
absolute value is at most $C\exp[-c(z+\delta l)/\sqrt l]$.
For fixed $\delta>0$ the sum is bounded by $C\exp(-c'\sqrt z)$,
since $(z+\delta l)/\sqrt l\ge\sqrt{2\delta z}+\delta\sqrt l/2$.
Use the least such $l$ for each $i$. By \eqref{a:preferred},
\[
 |i-i_0|\le\mathcal D_{q_*}(\pi)+2W
\]
for a path $\pi$ from $i$ to $j$. Taking $2\delta<\alpha/2$,
Lemma~\ref{a:strip} bounds every candidate score, with or without
the initial term, by
$CzA-(\alpha/2)A\mathcal D_{q_*}(\pi)/W$ outside the stated
exceptional event. At $i_0$ the initial term vanishes. Use
Lemma~\ref{a:lower} at the preferred displacement, with $u=2A$
and $p=1/2$, for a common lower bound $-CzA$. This proves both
claims.
\end{proof}

\begin{lemma}\label{a:width}
Under the stationary moment bound \eqref{a:profile}, $A_T^2\le C W_T$
uniformly in $T$ and $d$.
\end{lemma}
\begin{proof}
Otherwise choose a sequence of slopes and times for which $A_T^2/W_T$
tends to infinity. At each slope replace $T$ by a maximizer of this
ratio among the positive times up to it. At the resulting times
\eqref{a:recordcond} holds with $a_*=1$, $A\to\infty$ and
$\sqrt W=o(A)$. Take $h=m_T$ from Lemma~\ref{a:record}. In the
notation of Lemma~\ref{a:confinement}, stationarity gives
\[
 J_j=H_h(j)-H_0(j-c_h)-hb(d)-dc_h,\qquad \ex J_j=0 .
\]
For $L\ge1$ let $\widehat V_j$ be the free maximum restricted to
the tube $|i-j+q_*(h-t)|\le LW$ at layer $t$, with a floor at
$-LA$ even if there is no admissible path. We claim
\begin{equation}\label{a:tube}
 \|V_j-\widehat V_j\|_1+\|J_j-\widehat V_j\|_1
       \le C\sqrt{LW}+CA\exp(-c\sqrt L).
\end{equation}
Indeed, outside probability $C\exp(-c\sqrt L)$ both optimizers
lie in this tube and $V_j\ge-LA$, by Lemma~\ref{a:confinement}
after rescaling its parameter. Then $V_j=\widehat V_j$ and the
difference from $J_j$ is bounded by the initial oscillation on
$|i-i_0|\le(L+2)W$. Apply \eqref{a:osc}. On the exceptional event
use $-LA\le\widehat V_j\le V_j^+$ and Cauchy--Schwarz, since
the lemma also gives $\|V_j\|_2+\|J_j\|_2\le CA$. The resulting
polynomial in $L$ is absorbed by decreasing $c$.

Take $j'=j+\lceil 3LW\rceil+2$. The two restricted variables are
independent copies, since they depend only on disjoint sets of
arrivals. By \eqref{a:profile} on the initial and final layers,
$\|J_j-J_{j'}\|_1\le C\sqrt{LW}$. Conditional Jensen gives
\[
 \|\widehat V_j-\ex\widehat V_j\|_1
           \le\|\widehat V_j-\widehat V_{j'}\|_1,\qquad
 |\ex\widehat V_j|\le\|\widehat V_j-J_j\|_1 .
\]
Inserting $J_j,J_{j'}$ and applying \eqref{a:tube} bounds
$\ex|V_j|$ by $C\sqrt{LW}+CA\exp(-c\sqrt L)$. Divide by $A$,
let the sequence tend to infinity for fixed $L$, then send $L$
to infinity. This contradicts $\ex|V_j|\ge cA$, which follows
from the terminal version of Lemma~\ref{a:record}.
\end{proof}

\subsection{The reverse comparison and loss over the full time}
The next implication will be applied after establishing a spatial
variance lower bound. Its proof uses no strict concavity of $g$.

\begin{proposition}\label{a:upper}
Suppose in addition to \eqref{a:profile} that the stationary
profile satisfies
\begin{equation}\label{a:variance}
 \operatorname{Var}(Z_{i+k}-Z_i)\ge c k
                        \qquad(i\in\Z,\ k\ge2).
\end{equation}
Then, uniformly for $1\le h\le T$,
\begin{equation}\label{a:ratios}
 W_T\asymp A_T^2,\qquad A_T\ge c T^{1/4},\qquad
 W_T/W_h\le CT/h,\qquad A_T/A_h\le C\sqrt{T/h}.
\end{equation}
For $W_T$ consecutive sites $J$ on either boundary of a $T$-step
slab let $\Pi(J)$ be the crossing paths with one endpoint in $J$
and the other free. For every fixed $B\ge1$ there are $T_B$ and
$p_B>0$ such that for all $T\ge T_B$ and all such $J$,
\begin{equation}\label{a:fullloss}
 \pr\left\{\max_{\pi\in\Pi(J)} S_d(\pi)<-BA_T\right\}\ge p_B .
\end{equation}
\end{proposition}
\begin{proof}
For $X=Z_{i+k}-Z_i$ with $k\ge2$, centering, \eqref{a:variance}
and the fourth moment in \eqref{a:profile} give
\[
 \ex X^+=\tfrac12\ex|X|
       \ge \|X\|_2^3/(2\|X\|_4^2)\ge c\sqrt k.
\]
Fix a terminal $j$ and let $i<i'$ be the extreme starts having
displacements in $D_T$ to $j$. If $W\ge3$, then $i'-i=W-1\ge2$.
The stationary maximum pinned at $i$ has mean zero. Testing the two
starts yields
\begin{align*}
 0&=\ex\max_l\{K_{0,T}(l,j)+Z_l-Z_i\}\\
  &\ge \ex[(Z_{i'}-Z_i)^+]
        -\ex[K_{0,T}(i,j)^-]-\ex[K_{0,T}(i',j)^-]\\
  &\ge c\sqrt{W-1}-2(M+1)A
\end{align*}
by \eqref{a:free}. Thus $W\le CA^2$, also true for $W\le2$.
Lemmas~\ref{a:width} and~\ref{a:time} give the first two assertions
of \eqref{a:ratios}. Write $X_0=W_T/W_h$ and $s=T/h$. By
Lemma~\ref{a:comparison} and \eqref{a:dilation},
\[
 X_0\le Cs\max(1,A_T/(sA_h))
       \le C'(s+\sqrt{X_0}).
\]
Absorb the square root to obtain the remaining assertions.
In particular \eqref{a:recordcond} now holds with a common
$a_*>0$ at every $T$.

For \eqref{a:fullloss} center the moving coordinate of speed $q_*$
on the prescribed sites. By Lemma~\ref{a:strip} there is a fixed
$L=L(B)$ such that with probability at least $1/2$ every crossing
path in $\Pi(J)$ leaving the interval $[-LW,LW]$ in moving
coordinates scores below $-BA$. Indeed such a path has diameter at
least $(L-1)W$. By a bounded cover and the same lemma, choose
$z=z(B)$ so that with probability at least $1/2$ every segment
with an endpoint in this wider interval scores at most $zA$.
Both events are decreasing.

Choose an integer $N$ large, to be fixed independently of $T$,
and let $h=\lfloor T/N\rfloor$. For $T\ge2N$, \eqref{a:ratios}
gives $W/W_h\le CN$ and $A_h\ge c A/\sqrt N$. For sufficiently
large $T$ apply Lemma~\ref{a:record} at scale $h$. Starting at the
prescribed boundary, take $N$ consecutive strips of length $m_h$,
which fit since $Nm_h\le Nh\le T$. At the nearer boundary of each
strip require loss strictly greater than $A_h/8$ for every path
with endpoint in the wider moving interval. At that layer it is
a deterministic interval of length $2LW\le C LN W_h$. Each such
condition has probability bounded below by a positive constant
depending only on $B,N$ and the compact slope interval. All these
events and the two preceding ones are decreasing in the same array,
so their intersection has probability bounded below uniformly in
$T,d$ by positive association.

Every path staying in the wider interval scores at most
$zA-NA_h/8$ on this intersection, with $zA$ accounting for the
single remaining segment. Fix $N$ so large that
$c\sqrt N/8>B+z$. This proves \eqref{a:fullloss}. For a terminal
interval the strips are taken in reverse order using terminal
losses. In particular $B=2$ separates this event strictly from the
threshold $-A_T$ used in Proposition~\ref{prop:scale}\textup{(iii)}.
\end{proof}

\section{Stationary profiles before shape regularity}\label{app:row}

We give the construction used in Appendix~\ref{app:strip}. Only
Lemma~\ref{a:shape} from that appendix is needed to start it. This
order matters since the contact of a supporting line is not yet
known to be unique. We use the row comparison of \cite[Sec.~2]{landscape}
and give its details, including the sign in the comparison of two
translations.

\begin{lemma}\label{lem:stat}
Put $q=b(d)$, $p=b(d)+d$, and $\mu=1/2$. There exists a field of
height differences with jointly stationary law under lattice translations
of the differences and the weights. It satisfies \eqref{eq:update},
has means $p,q$ for positive horizontal and vertical unit increments in
axis coordinates, and its within-layer increments are independent of
later weights. Along either axis, and along a time layer, the centered
increment over $k\ge1$ steps has $L^s$ norm at most $Cs\sqrt{k}$ for
$s\ge1$, uniformly on compact slope intervals.
\end{lemma}

\subsection{Growing rows}
Write $(i,r)$ for axis coordinates, so the layer is $i+r$.
Lemma~\ref{a:shape} gives $p,q>\mu$ with uniform gaps on compact slope
intervals. For example, take $v=1/h$ in $b(d)$ and use the gain
$c/\sqrt h$ over the axis value for large fixed $h$. Use $1-1/h$
for the other axis.

For the horizontal comparison shift the weights to $Y=1+U$ and
write $P=1+p$. The survival function $S(a)=\pr(Y>a)$ satisfies
\begin{equation}\label{row:surv}
 S(a+b)\le S(a)S(b)\quad(a,b\ge0).
\end{equation}
If either argument is below one, use monotonicity. Otherwise the
left side is zero. Start from $h_i^0=Pi$ and update with independent
rows by
\[
 (\Psi h)_i=\max_{a\le i}\left(h_a+\sum_{l=a}^i Y_l\right)
           =Y_i+\max(h_i,(\Psi h)_{i-1}),\qquad h^{r+1}=\Psi h^r .
\]
Subtracting $i+r$ from $h_i^r$ gives the recursion with weights $U$
and initial row $pi$. At fixed positive depth $r$, a path of horizontal
displacement $m$ uses $m+r$ weights, and the number of choices is
at most $\binom{m+r}{r}$. Since $P>\ex Y$, the probability that
some such path scores at least $Pi+z$ including the initial height
is at most $C_r\exp[-c(m+z)]$ for $z\ge0$. This follows by an
exponential bound on the sum, absorbing the polynomial in $m$ at
fixed $r$. The zero-displacement competitor scores at least $Pi$.
The maxima are attained, the rows are nondecreasing, and $h^r_i-Pi$
is integrable and stationary in $i$.

\subsection{A comparison of translations}
For a row $h$ translate its values one place by moving $h_l$ linearly
to $h_{l+1}$ in increasing order of $l$. During segment $l$, entries
to the left are already translated and entries to the right are
unchanged. Let $Q$ be a finite composition of further independent row
updates, possibly the identity. For $i<j$ and a bounded smooth
nondecreasing function $\phi$ with bounded derivative set
\[
 \mathcal M(h,Q)=\ex\int\phi(Q_j-Q_i)\,dQ_j .
\]
Here $Q_i,Q_j$ are the outputs along the translation and the integral
is the sum along its successive segments. For $h=h^r$, the outputs
depend almost surely on only finitely many input entries throughout
the motion. Indeed, every intermediate profile lies between $h$
and its translate. At both extremes the preceding path bound, applied
at total depth, excludes all sufficiently distant contributing starts,
also when tested against the fixed lower competitor at the smaller
profile. A maximizing path to an output starting very far to the
left on the intermediate row must have started at least as far left
on the initial row. The outputs are nondecreasing during the motion.
The expected total increase of $Q_j$ is $P$ by translation invariance
of the rows and of the independent updates. In particular the absolute
integral has expectation at most $P\|\phi\|_\infty$.

For a fresh row update $\Psi$ we claim
\begin{equation}\label{row:comparison}
 \mathcal M(\Psi h,Q)\le\mathcal M(h,Q\circ\Psi).
\end{equation}
Subtract a constant to make $\phi\le0$, which changes both sides by
the same amount. Put $y=\Psi h$. Consider two coordinates $X,Z$
at positions $l,l+1$ of an input to $Q$. To the left fix the entries
$y_{a+1}$, $a<l$. To the right continue the row recursion from $Z$,
with the row $h$ and subsequent weights fixed. Each observed output
is a maximum of constants and translates of $X$ or $Z$, allowing
absent terms. The Jacobian of $(Q_i,Q_j)$ with respect to $(X,Z)$
has nonnegative determinant wherever the maxima are differentiable.
Indeed, a negative determinant requires a maximizer using $Z$ for
$i$ and one using $X$ for $j$. Their starting positions are in
reversed order. Exchanging tails at a meeting forces an equality
between competing affine terms with different gradients. For the
identity map the order is immediate. Thus the curl of the form
$\phi(Q_j-Q_i)\,dQ_j$ in the $(X,Z)$ plane is
\[
 -\phi'(Q_j-Q_i)\det\frac{\partial(Q_i,Q_j)}{\partial(X,Z)}\le0 .
\]
On the bounded polygons used below Green's formula is applicable by
subdivision into affine regions. Tangential derivatives agree on
shared line segments and the boundary integrals there cancel.

Fix $l\le j$, write $c_0=y_l$, $c_1=\max(c_0,h_{l+1})$,
$w=Y_{l+1}$, and let $V$ be an independent copy of $w$. Conditional
on $h$, the weights through $l$, those beyond $l+1$ and the further
rows, the output maps above are independent of $w,V$. Direct
translation of $y$ moves horizontally from $(c_0,c_1+w)$ to
$(c_1+w,c_1+w)$. For translation of $h$ followed by $\Psi$ use
$Y_{a+1}$ at $a<l$, $V$ at $l$, and $Y_a$ at $a>l$. This is valid
since only the expectation of each segment is compared. The updated
value at $l-1$ is then $c_0\ge h_l$. The image curve is
\[
 c_0+V\le X\le c_1+V,\qquad Z=\max(h_{l+1},X)+w .
\]
Prepend its portion from $c_0$ to $c_0+V$. Append to the direct curve
a vertical increase of $Z$ by $V$ at $X=c_1+w$. At index $l+1$ the prepended motion varies the entry there from
$y_{l+1}$ to $y_{l+1}+V$, with the entry at $l$ fixed at $y_{l+1}$.
With the same later weights and the same $Q$, this is exactly the
appended motion at $l$.

Exchange $w,V$ on the extended image curve. Its right endpoint now
agrees with that of the extended direct curve. The horizontal
integrals from $c_0$ to $c_1$ have the same expectation. Close the
remaining curves at $X=c_1$ by a vertical segment, whose expected
integral vanishes by exchangeability. In coordinates $u=X-c_1$,
$v=Z-c_1$, Green's formula for the direct curve followed by the
reversed image gives the integral of the curl with limits
$0\le u\le w$ and $w\le v\le V+u$, using signed integration when
the latter limits reverse. The direct horizontal edge has positive orientation where
$w<V+u$ and negative orientation where $w>V+u$. Conditional
on the fixed data the curl is independent of $w,V$. By Fubini's
theorem it is weighted, for $u,v\ge0$, by the expected multiplicity
\[
 \ex\big[\ind_{\{w>u\}}(\ind_{\{V+u>v\}}-\ind_{\{w>v\}})\big]
       =S(u)S(v-u)-S(\max(u,v)).
\]
It vanishes for $v<u$ and is nonnegative otherwise by
\eqref{row:surv}. The expected integral is therefore nonpositive.

All added segments have bounded length and the output maps are
Lipschitz. Summing from $-N$ to $j$ cancels the intermediate
corrections in expectation. The final appended motion leaves $Q_j$
fixed, and the first prepended motion on the right has nonpositive
integral and may be dropped. Letting $N$ tend to infinity proves
\eqref{row:comparison}.

Iterate back to the linear row. An intermediate translate of this row
is the original profile plus a nonincreasing function of position.
Such an addition can only decrease $Q_j-Q_i$. Indeed, multiply the
perturbation by a parameter from zero to one. At differentiability
points the derivatives of the two maxima are its values at ordered
maximizing starts. These starts can be taken in order by exchanging
meeting paths. Integrate the derivative inequality. On the linear
row the total increase of $Q_j$ is exactly $P$. Thus
\begin{equation}\label{row:ineq}
 \mathcal M(h^r,\mathrm{id})\le P\ex\phi(h^r_j-h^r_i).
\end{equation}
Approximation extends this inequality to bounded continuous
nondecreasing functions.

\subsection{Moments along the axes}
Take $i=-1$, $j\ge0$, $\xi_j=h^r_j-h^r_0$, and $\phi=G'$ for
$G(x)=\exp(\theta x/P)$ on $x\ge0$, $|\theta|\le1/2$. Extend by
the tangent below zero and, for $\theta>0$, above a large cutoff.
During the only segment on which $h^r_j$ changes, the value at $-1$
has become $h^r_0$. By stationarity \eqref{row:ineq} becomes
\[
 \ex\{G(\xi_{j+1})-P G'(\xi_{j+1})\}\le\ex G(\xi_j).
\]
The expression in braces is at least $(1-\theta)G(\xi_{j+1})$,
also on the upper tangent. Iterate and remove the cutoff by monotone
convergence. For $k\ge1$,
\[
 \ex\exp\bigl(\theta(\xi_k-Pk)/P\bigr)
       \le \left(\frac{\exp(-\theta)}{1-\theta}\right)^k
       \le \exp(2k\theta^2).
\]
Taking $\theta=\pm1/(2\sqrt k)$ yields $\|\xi_k-Pk\|_s\le Cs\sqrt k$.
The dyadic summation in \eqref{a:osc} gives the same estimate for
the maximum absolute centered increment over $k$ positions.

Return to unshifted rows $h_i^r$ by subtracting $i+r$. For $r\ge1$
the vertical increment $h_0^{r+k}-h_0^r$ equals
\[
 \max_{m\ge0}\{B_m+G_{\rm arr}((-m,r),(0,r+k))-pm\},
 \qquad B_m=h^r_{-m}-h^r_0+pm ,
\]
where $G_{\rm arr}$ counts arrivals. Allowing horizontal steps on
the initial row is harmless since that row already satisfies its
recursion. For a sufficiently large fixed integer $D$, restriction
to $m\le Dk$ loses a nonnegative error with tail bounded by
$C\exp[-c(k+z)]$ at $z>0$. Indeed put $a=(p-\mu)/8$. For $m>Dk$
each of the events
\[
 B_m>am+z/2,\qquad G_{\rm arr}-pm>-2am+z/2
\]
has probability at most $C\exp[-c(m+z)]$. For the first use the
horizontal exponential estimate at a small fixed parameter. For
the second apply the bounded-sum exponential estimate to each of
$\binom{m+k}{k}$ paths. Their logarithmic number is $o(m)$
uniformly as $D\to\infty$, and $p-2a-\mu>0$. Sum over $m$ and
use the nonnegative vertical competitor. The two variables may
share weights in row $r$. Only a union bound on marginal tails
was used.

On the restricted range, replacing $B_m$ by zero costs at most
$Cs\sqrt k$ in $L^s$ by the horizontal maximum estimate. The resulting
maximum depends on at most $(D+1)k+1$ independent layers and changing
one layer changes it by at most one. Its centered $L^s$ norm is at
most $Cs\sqrt k$. Its mean $m_k$ is independent of $r$, and
Lemma~\ref{a:shape} and the union bound over the possible starts give
\[
 \lim_{k\to\infty}m_k/k
 =\sup_{0\le z\le D}\{(1+z)g(z/(1+z))-pz\}=q.
\]
Indeed the fluctuation of the maximum relative to the largest mean
is $O(\sqrt{k\log(k+1)})$ and the deterministic error has the
same bound by \eqref{a:mean}. The supporting line gives the last
upper bound, and $z=v/(1-v)$ at a contact $v$ attains it after
increasing $D$. The contacts stay uniformly away from the axes.

\subsection{Passage to stationary increments}
Recenter at a uniform independent row in $\{1,\ldots,N\}$ and
subtract the height at the new origin. Below row zero of the original
construction extend the heights by $pi$. Give all missing sites fresh
independent weights. Unit-increment moment bounds give tightness of
each coordinate, hence of the countable product by choosing compact
coordinate ranges with summable error probabilities. Pass to a
weakly convergent subsequence. Horizontal stationarity holds already
before passage to the limit. A vertical translate changes expectations
of bounded tests by $O(1/N)$ for each fixed translation. Every
fixed finite region lies above the initial row with probability
tending to one, so the local continuous recursion and additivity
pass to the limit.

For fixed recentering depth, differences within one time layer depend
only on weights at or before that layer. The law of later weights
is independent of the chosen depth. Factorization of bounded
continuous finite-coordinate tests therefore survives averaging
and weak convergence, giving the claimed independence.
Uniform integrability gives horizontal mean $p$. If $q'$ is the
vertical mean, then $|kq'-m_k|\le C\sqrt k$ for each $k$, so $q'=q$.
Passing the centered bounds by truncation gives $Cs\sqrt k$ on
both axes. Split a displacement within a layer into two axial
displacements to obtain \eqref{a:profile}. This proves
Lemma~\ref{lem:stat}.

\section{Identifying the stationary field and closing the comparison}
\label{app:identification}

\subsection{Differentiability and the original array}
\begin{lemma}\label{lem:stationary-agreement}
The shape is differentiable at every interior speed. For each fixed
$d$ the stationary increments in Lemma~\ref{lem:stat}, reflected to
the departure convention, are the limits of passage differences for
all sequences whose limit directions belong to the contact interval
of $d$. The statement is almost sure simultaneously for every pair
of vertices and every such sequence. For deterministic sequences the
convergence also holds in $L^1$.
\end{lemma}
\begin{proof}
Apply Lemma~\ref{a:width} using Lemma~\ref{lem:stat}. We have
$A_T^2\le C W_T$ and $T\le CW_T A_T^2$ by Lemma~\ref{a:time}.
These imply $W_T^3\ge c T A_T^2$ and $A_T\le C\sqrt T$.
Consequently, with $s_T=A_T/T$,
$\ell_d(s_T)\ge c s_T^{2/3}$ by Lemma~\ref{a:comparison}.
For small $s>0$ the first dyadic $T$ with $s_T\le s$ has
$s_T>s/2$ by monotonicity of $A_T$. Thus $\ell_d(s)\ge c' s^{2/3}$.
If two supporting slopes at a point differ by $a>0$, their lines
give $\ell_d(s)\le4s/a$ for their midpoint slope $d$, impossible
as $s\downarrow0$. In particular the contact intervals of distinct
slopes are strictly ordered, even before we know each is a singleton.

In departure coordinates write $B_d$ temporarily for the reflected
field. It is additive, its unit means are $p,q$, and
\[
 B_d(x,z)\ge G(x,z),\qquad
 \min_{j=1,2} B_d(x,x+e_j)=\omega_x .
\]
These facts follow by telescoping the recursion. A path following
minimizing edges realizes equality for each of its endpoints.
Every limit speed along such a path belongs to the contact interval.
Indeed the $L^s$ estimates on the two axes give an exponential tail
at scale $\sqrt l$ for centered increments to each prescribed endpoint
at distance $l$. The bound follows by splitting the displacement and
taking $s$ proportional to the deviation in these units. Take the
union over the $l+1$ endpoints. Deviations of size $\epsilon l$
have summable probability, and the same holds for passage values
by \eqref{a:mean} and the layer bound. Off any neighborhood of the
contact interval the deterministic gap is uniformly positive. The
probability of an equality endpoint there at distance $l$ is therefore
at most $C\exp(-c\sqrt l)$.

Couple the fields at $d$ and at $d\pm1/m$ for all $m\ge1$ over the
same weights by their conditional laws, which exist on these
countable products of standard Borel spaces. For $y=x+e_1$ the
finite difference $D(z)=G(x,z)-G(y,z)$ is nonincreasing in the
horizontal position of $z$ on each common reachable layer, by path
exchange. Take equality paths from $x$ at $d-1/m$ and from $y$
at $d+1/m$. Their endpoints $z_R,z_L$ on a common sufficiently
late layer bracket a whole neighborhood of the middle contact
interval, by strict order. For all $z$ there,
\[
 B_{d-1/m}(x,y)\le D(z_R)\le D(z)\le D(z_L)\le B_{d+1/m}(x,y).
\]
The first inequality uses equality from $x$ and the last uses equality
from $y$. For the endpoints $z_x,z_y$ of the two middle-slope equality paths
we have $D(z_y)\le B_d(x,y)\le D(z_x)$. Both endpoints eventually
lie in the bracketed region. This gives the same two outer bounds
for $B_d(x,y)$ without any ordering assumption on the coupled fields.
For $y=x+e_2$ reverse the order and the roles of the two outer
slopes.

The nonnegative widths have means tending to zero by continuity of
$p,q$. Their infimum is zero almost surely. The countably many
brackets just constructed thus prove the simultaneous limit. For
$L^1$ convergence keep one pair of outer slopes fixed. At a
deterministic target in the middle neighborhood on layer $l$, the
failure probability is at most $C\exp(-c\sqrt l)$ by the equality
path estimate. On failure the finite difference is bounded by
$O(l)$, while on success the fixed bracket is integrable.
This gives uniform integrability. Telescope along a fixed lattice
walk to treat arbitrary pairs. Finally a deterministic sequence of
targets at a chosen contact gives a measurable realization on the
original weights. Taking all lattice pairs, then a countable family
of slopes, gives the coupling used in Section~\ref{s:input}.
\end{proof}

\subsection{Terminal increments of a priced maximum}
We need one consequence of the $L^1$ assertion. For finitely many
fixed sources $a_i$ with deterministic prices $\lambda_i$ let
\[
 M(z)=\max_i\{\lambda_i+G(a_i,z)\}.
\]
Let $z$ follow a deterministic sequence to a fixed contact of $d$. Put
$\widehat\omega_x=\omega_{z-x}$. For one source $a$ path reversal
gives
\begin{align*}
 G(a,z)-G(a,z-e_2)
   &=\widehat G(0,z-a)-\widehat G(e_2,z-a)\\
   &\hspace{12mm}+\widehat\omega_{e_2}-\widehat\omega_0 .
\end{align*}
All endpoints are feasible for sufficiently remote $z$. The reversal
exchanges arrivals and departures, accounting for the two corrections.
The increment of the maximum lies between the extreme individual
increments. Lemma~\ref{lem:stationary-agreement}, applied in the
reversed array whose law is fixed, gives the same leading term
for each source. Each error has the $L^1$ norm for the deterministic
target $z-a_i$ in a fixed array, and their maximum in absolute value
is bounded by the sum. Thus
\begin{equation}\label{eq:terminal}
 M(z)-M(z-e_2)=\widehat B_d(0,e_2)+
            \widehat\omega_{e_2}-\widehat\omega_0+o_{L^1}(1).
\end{equation}
The leading term has mean $q$ and a fixed integrable law. Consequently
if $T_z$ are uniformly bounded and converge in probability to a
function of the original array, then
\begin{equation}\label{eq:decor}
 \ex[T_z\{M(z)-M(z-e_2)-q\}]\longrightarrow0.
\end{equation}
Truncate the integrable term, replace the tests by their limit in
$L^1$, and approximate both bounded functions in $L^1$ by functions
of finitely many coordinates. Such approximations exist by martingale
convergence on an increasing exhaustion. The two finite sets of
coordinates are disjoint for large $z$, so their expectations factor.
The approximation errors are uniform under reflection and translation.

\subsection{A lower bound on spatial variance}
\begin{lemma}\label{lem:insert}
For $V_d(k)=\operatorname{Var} B_d(0,(k,-k))$ and $k\ge1$,
\begin{equation}\label{eq:insertion}
 V_d(k+1)-V_d(k)\ \ge\
     \ex[(U-p)_+^2]+\ex[(U-q)_+^2]\ \ge\ c>0 .
\end{equation}
Here $U$ is uniform on $[0,1]$.
\end{lemma}
\begin{proof}
For $r,u\ge1$ integers put $A_0=0$, $C_0=(r,-u)$,
$m=-pr+qu$, $X_{r,u}=-B_d(A_0,C_0)-m$ and
$\Lambda_{r,u}(s)=\ex[(s+X_{r,u})_+]$. We prove, for almost
every real $s$,
\begin{equation}\label{eq:stoploss}
 \Lambda_{r,u+1}(s)-\Lambda_{r,u}(s)\ge
 \ex\big[\ind_{\{s+X_{r,u}\le0\}}(U'-q+s+X_{r,u})_+\big]
\end{equation}
with $U'$ independent and uniform.

\smallskip\noindent
\emph{A predictable assignment of weights.}
Use prices $0,\lambda=s-m$ at $A_0,C_0$ in array zero. Call a
reachable site left if the first source wins the priced competition
there, including ties, and right otherwise. Departure weights mean
that the color is determined before the site's weight is read.
At the first layer where both sources are active the two reachable
intervals are disjoint. If $r\ge u$ the left interval ends at
$r-u<r$, and if $r<u$ the first source has just appeared at zero.
The right interval starts at $r$. At subsequent layers the right
sites form a final interval. The first right index can stay fixed
or advance by one, since only the site above it can have parents of
both colors. While there is a gap, each interval simply expands one
place to the right at each step.

Construct array zero from a product array one, in increasing layer
order. At a left site $a$ read the weight of array one at $a$.
At a right site read its weight at $a-e_2$. These indices are
distinct. A collision would require a left site and a right site
one layer later at the same horizontal index, excluded by the
boundary rule. Before the later source appears there is only one
color and the same assertion holds at the transition by the strict
separation just checked. At each finite stage the read array has
product law and all unused coordinates remain fresh conditional on
the history. This follows by induction, since each next index is
chosen from unused indices by the revealed data. Each active layer
is finite. We may complete the array outside the two forward cones
with independent weights.

\smallskip\noindent
\emph{Inserting one site.}
For a common distant terminal $z$ let
\[
 Y_z=\lambda+G_0(C_0,z)-G_0(A_0,z),\qquad
 G_* = G_0(A_0,z)+(Y_z)_+ .
\]
In array one let $M$ use the sources $A_0,C_0-e_2$ at prices
$0,\lambda-q$. On $\{Y_z\le0\}$ a maximizer from $A_0$ stays
left. A maximizer from $C_0$ begins right. Along this path weak
preference for $A_0$ persists once attained, by continuing along
the same maximizing suffix. The change of color therefore occurs
once and is a vertical step $a\to a+e_2$ from the first right site.
A horizontal step from a right site has no competing left parent.
Translate the right portion down by $e_2$ and keep the left portion.
Join $a-e_2$ to $a+e_2$ through $a$.

The extra departure weight at $a$ in array one has not been used.
Its only possible preimages were $a$ and $a+e_2$. At $a$ the rule
read $a-e_2$, and at $a+e_2$ it reads $a+e_2$ if that layer is
revealed. The path and switching index are determined by the read
history through the layer just before $z$. Conditional freshness at
this random unused site follows by splitting over the finite lists of
read indices and the chosen index. Testing the unchanged left path
and the extended right path in array one gives
\[
 M(z)-G_* \ge (\omega^{(1)}_a-q+Y_z)_+
                    \quad\text{on }\{Y_z\le0\}.
\]
Fix $s$ and perform the assignment once for all terminal layers.
In the conditional expectation of this bound given the read history
we may replace $\omega^{(1)}_a$ by an independent uniform variable
$U'$. No independence of the inserted weight and the maximum in
array one is needed. On $\{Y_z>0\}$ a maximizing path from $C_0$ stays right. Translating
the whole path shows $M(z-e_2)\ge G_*-q$. Consequently
\[
 M(z)-G_*\ge M(z)-M(z-e_2)-q\quad\text{on }\{Y_z>0\}.
\]

\smallskip\noindent
\emph{Limits and integration.}
In $\ex[M(z)-G_*]$ the two unpriced first-source terms cancel
because both arrays have product law. The priced differences converge in $L^1$ to variables with
laws $s+X_{r,u}$ and $s+X_{r,u+1}$, respectively. Moving the second
source increases its mean advantage by $q$ and its price decreases
by $q$. Taking positive parts gives the terms on the left of
\eqref{eq:stoploss}. At continuity points $s$ of the law of $-X_{r,u}$, the
indicators of $\{Y_z>0\}$ converge in probability to a function of
array one. Indeed every such indicator is a function of that array,
so the probability limit has a measurable version there. The
completion outside the reachable cones is immaterial. Apply
\eqref{eq:decor} to get zero limiting contribution on $\{Y_z>0\}$.
On the complementary event first average over the unused weight.
The resulting bounded function has at most a discontinuity at zero,
which proves \eqref{eq:stoploss}. Although the assignment depends on
$s$, the marginal law of $X_{r,u}$ does not.

For a centered square-integrable $X$ one has
\[
 \int_{\R}\{\ex[(s+X)_+]-s_+\}\,ds=\tfrac12\ex X^2 .
\]
Subtract $X\ind_{\{s>0\}}$ inside the expectation to obtain a
nonnegative triangle of area $X^2/2$. Integrating \eqref{eq:stoploss}
gives a variance gain of at least $\ex[(U-q)_+^2]$ when $u$ is
increased by one, since for fixed $X,U'$ the right side integrates
to $(U'-q)_+^2/2$. Reflection about the diagonal interchanges
$p,q$ and replaces $d$ by $-d$. Translation and antisymmetry
interchange the two sources after reflection. By the uniqueness of
the directional limits this identifies the variance at $(r,u,d)$
with that at $(u,r,-d)$. Increasing $r$ thus gains at least
$\ex[(U-p)_+^2]$. Add the gains along $(k,k)$, $(k,k+1)$,
$(k+1,k+1)$. At any contact $v$,
$\min(p,q)\le vp+(1-v)q=g(v)\le\sup g<1$ by
Lemma~\ref{a:shape}, proving uniform positivity.
\end{proof}

\begin{lemma}\label{lem:scale-close}
For one common choice of $r_0$ on the enlarged compact slope interval
and $1\le h\le T$,
\[
 W_T\asymp A_T^2\asymp T\ell_d(A_T/T),\qquad
 T\le C W_T A_T^2,\qquad W_T/W_h\le C T/h.
\]
For every fixed $B\ge1$ the full-length loss \eqref{a:fullloss}
holds uniformly at all sufficiently large times.
\end{lemma}
\begin{proof}
By stationarity and Lemma~\ref{lem:stationary-agreement} the variance
in \eqref{a:variance} is $V_d(k)$. Summing \eqref{eq:insertion} from
one to $k-1$ gives $V_d(k)\ge c(k-1)$, sufficient for $k\ge2$.
Apply Proposition~\ref{a:upper}, Lemma~\ref{a:comparison} and
Lemma~\ref{a:time}. In particular the lower variance bound used to
close the argument was obtained before any power comparison of
widths or strict concavity of the shape.
\end{proof}

\section{Comparing times and nearby directions}\label{app:power}

For a slope $d$ put $s_n(d)=A_n(d)/n$ and
\[
 I_d(s)=\{x\in[0,1]:\psi_d(x)\le s\},\qquad
 \psi_d(x)=b(d)+dx-g(x).
\]
This is a closed interval of length $\ell_d(s)$ for $s\ge0$.
A contact is a point of $I_d(0)$. We allow this interval to have
positive length until Corollary~\ref{b:contact}.

Fix compact slope intervals $J_0,J_1,J_2$ with each in the interior
of the next. Use a single choice of $r_0$ in \eqref{eq:defW} for
$J_2$. We suppress $d$ when it is fixed.
Lemma~\ref{lem:scale-close} gives, for $d\in J_2$ and $1\le h\le n$,
\begin{equation}\label{b:input}
 W_n\asymp w_n=A_n^2\asymp n\ell_d(s_n),\qquad
 n\le C W_n A_n^2,\qquad W_n/W_h\le Cn/h.
\end{equation}
In particular $c n^{1/4}\le A_n\le C\sqrt n$ since $W_n\le n+1$.
We also use the loss estimate of that lemma. For each fixed $B\ge1$,
at every sufficiently large $n$, with probability at least $p_B>0$
all paths of length $n$ from a prescribed interval of $W_n$ sites
have $S_d\le -B A_n$. The threshold on $n$ and $p_B$ are uniform
on $J_2$.

\subsection{Variation of the supporting slope}

The interior differentiability proved in
Lemma~\ref{lem:stationary-agreement} implies continuity of $g'$ there
by concavity. All finite-slope contacts are interior. Uniformly over
$d\in J_1$, the intervals $I_d(2s_n)$ stay in a compact subinterval
of $(0,1)$ for large $n$, and $g'$ maps them into $J_2$.
Indeed $s_n\to0$ uniformly and $b$ is Lipschitz with constant one.
Any limit of pairs $(d,x)$ with $x\in I_d(2s_n)$ as $n\to\infty$
therefore consists of a slope and a contact, where $g'(x)=d$.
The same assertion holds with $J_0,J_1$ in place of $J_1,J_2$.

\begin{lemma}\label{b:sensitivity}
Uniformly for $d\in J_1$ and all large $n$,
\begin{equation}\label{b:gradient}
 x\in I_d(2s_n)\quad\Longrightarrow\quad
 |g'(x)-d|\le C/A_n .
\end{equation}
\end{lemma}

\begin{proof}
Write $A=A_n(d)$ and $s=A/n$. If $g'(x)\ne d$, put
\[
 e=\tfrac12(d+g'(x)),\qquad
 \lambda=|d-e|,\qquad \tau=(d-e)/\lambda .
\]
Take any contact $z$ of $e$. Then $\psi'_d(z)=\tau\lambda$,
$\psi'_d(x)=2\tau\lambda$ and $\tau(x-z)>0$ by convexity.
The tangent at $z$ and the change of supporting line give
\begin{align}
 \psi_d(z)+\lambda|x-z|&\le \psi_d(x)\le 2s,\label{b:tangent}\\
 \psi_e(y)&=\psi_d(y)-\psi_d(z)-\tau\lambda(y-z).\label{b:tilt}
\end{align}
For $\tau(y-z)\le0$, \eqref{b:tangent} and $\psi_d\ge0$ give
$\psi_e(y)\ge\lambda|y-z|-2s$. For $\tau(y-z)\ge0$, use the
tangent at $x$ in \eqref{b:tilt} to obtain
\[
 \psi_e(y)\ge \lambda|y-z|+\psi_d(x)-\psi_d(z)-2\lambda|x-z|
 \ge \lambda|y-z|-2s .
\]
Thus with $A'=A_n(e)$,
\begin{equation}\label{b:tiltwidth}
 \lambda (A')^2\le C\lambda n\ell_e(A'/n)\le C(A'+2A).
\end{equation}
Here $e\in J_2$, so \eqref{b:input} applies with the same constants.

To bound $A'$ from below, let $j=c_n(e)$ be the preferred
displacement at slope $e$, and set $u=j/n$. Denote the score
maximum to $(n,j)$ from the origin at slope $f$ by $K_n^f(j)$.
Concatenating blocks of displacement $j$ and taking the shape limit
gives
\[
 n\psi_e(u)\le -\ex K_n^e(j)\le\ex[(K_n^e(j))^-]\le A'.
\]
Consequently $n\lambda|u-z|\le A'+2A$. In the same array the
difference in the two scores is deterministic, with
\[
 K_n^e(j)-K_n^d(j)
 =n\{\psi_d(z)+\tau\lambda(u-z)\}\le A'+4A .
\]
If $A'\le A$, apply the loss estimate with $B=10$ at slope $d$
to a starting interval containing the origin. On this event
$K_n^e(j)\le-5A$, so $A'\ge 5p_{10} A$. In all cases
$A'\ge \min(1,5p_{10})A$. Division in \eqref{b:tiltwidth} now
gives $\lambda A\le C$. This proves \eqref{b:gradient}, including
the immediate case $g'(x)=d$.
\end{proof}

\begin{corollary}\label{b:contact}
For some $q>1$, uniformly on $J_1$ at large $n$,
\begin{equation}\label{b:growth}
 \ell_d(2s_n)\ge q\ell_d(s_n).
\end{equation}
Every finite slope has a unique contact $v(d)$, and
$g'\colon(0,1)\to\R$ is a decreasing homeomorphism with inverse $v$.
Moreover, for some $a_0>0$,
\begin{equation}\label{b:inradius}
 [v(d)-2a_0w_n/n,v(d)+2a_0w_n/n]\subset I_d(s_n)
\end{equation}
uniformly on $J_1$ at large $n$.
\end{corollary}

\begin{proof}
The endpoints of $I_d(s_n)$ and $I_d(2s_n)$ are interior and
attain the indicated levels. By \eqref{b:gradient}, the distance
between corresponding endpoints is at least $s_n A_n/C=w_n/(Cn)$.
This proves \eqref{b:growth} by \eqref{b:input}. The same argument
from any contact to either endpoint of $I_d(s_n)$ gives the radius
in \eqref{b:inradius}. Both lengths in \eqref{b:growth} tend to
$\ell_d(0)$ by continuity from above at zero, hence $\ell_d(0)=0$.
Since the intervals of slopes can be chosen arbitrarily, every
finite slope has a unique contact. A repeated value of $g'$ would
give two contacts of that slope. Thus $g'$ is strictly decreasing,
and is onto since all finite slopes have interior contacts. This
also proves continuity of its inverse. Testing the maximum defining
$b$ at the contacts of $d$ and $d+t$ bounds
$(b(d+t)-b(d))/t$ between $-v(d)$ and $-v(d+t)$ for $t\ne0$.
Hence $b'(d)=-v(d)$.
\end{proof}

\subsection{Power bounds in time}

\begin{lemma}\label{b:expansion}
There is an integer $L>1$ such that $W_{Lh}>2W_h$ for every $h\ge1$
and every $d\in J_1$.
\end{lemma}

\begin{proof}
Fix $n\ge h$ with $W_n\le2W_h$. Then $A_n\le C A_h$ by
\eqref{b:input}. Let $\pi$ maximize the score from $(0,0)$ to
$(n,c_n(d))$. By the definition of the preferred displacement,
$\pr\{S_d(\pi)<-4A_n\}\le1/4$. Apply the strip bound
in Lemma~\ref{a:strip} at duration $n$ to two deterministic windows,
one containing the initial point and the other the terminal point,
in coordinates $i-v(d)t$. We may use this contact as the moving
speed by Lemma~\ref{a:comparison}. Outside an event of probability
at most $1/4$, every prefix and every suffix has score at most
$C A_n$, and the full path satisfies
\[
 S_d(\pi)/A_n+c\,\ddiam_d\pi/W_n\le C .
\]
It follows that, with probability at least $1/2$, the path stays in
$|i-v(d)t|\le C W_n$ and every segment scores at least $-C A_n$.
For the latter assertion subtract from the full score the scores
of the complementary prefix and suffix.

Thus for fixed constants $D,B$ with $B>1$, on this event each
complete block $[jh,(j+1)h]$ admits a path of score strictly above
$-B A_h$ starting in
\[
 \{i\in\Z: |i-v(d)jh|\le D W_h\}.
\]
Here $B$ is chosen strictly larger than the bound on segment loss
in units of $A_h$. Cover this deterministic starting interval by
at most $\lceil 2D\rceil+2$ intervals of $W_h$ sites. For large
$h$, the loss estimate at duration $h$ and positive association
of the decreasing loss events give probability at least
$p=p_B^{\lceil 2D\rceil+2}>0$ that no such path exists in this block.
The existence events use only arrivals in the layers
$jh+1,\ldots,(j+1)h$, and hence are independent across blocks.
Taking $p$ smaller if necessary, we have
\[
 \tfrac12\le (1-p)^{\lfloor n/h\rfloor}.
\]
This bounds $n/h$ uniformly. For bounded $h$ the same conclusion
follows from $c\sqrt n\le W_n\le2(h+1)$ by \eqref{b:input}.
Choose $L$ larger than the resulting bound.
\end{proof}

\begin{lemma}\label{b:power}
For some $0<\kappa<1/4$, uniformly for $d\in J_1$ and $1\le h\le n$,
\begin{equation}\label{b:powers}
 c(n/h)^\kappa\le W_n/W_h\le C(n/h)^{1-\kappa}.
\end{equation}
The same bounds hold for $w_n/w_h$.
\end{lemma}

\begin{proof}
For $L^j h\le n<L^{j+1}h$, monotonicity of $A_n$ and
\eqref{b:input} give $W_n\ge c W_{L^j h}\ge c 2^j W_h$
by Lemma~\ref{b:expansion}. This gives the lower power with exponent
$\log 2/\log L$.

For the upper bound write $Z_t=\ell_d(s_t)$. By \eqref{b:input},
$s_n/s_h\le C\sqrt{h/n}$. Choose a fixed integer $N>1$ large
enough that $2s_{Nt}\le s_t$ for every $t\ge1$.
For all $t\ge H$ with $H$ sufficiently large, \eqref{b:growth} yields
\[
 q Z_{Nt}\le\ell_d(2s_{Nt})\le Z_t .
\]
For $h\ge H$, take $j$ such that $N^j h\le n<N^{j+1}h$.
Then $Z_{N^j h}\le q^{-j}Z_h$. To handle the last interval, recall
that $\ell_d(\alpha s)\le\alpha\ell_d(s)$ for $\alpha\ge1$,
by contracting the larger interval towards a contact by the factor
$1/\alpha$. As $s_n\le C s_{N^j h}$, this gives $Z_n\le C Z_{N^j h}$.
We have iterated the exact contraction for $Z$, so the comparison
constants in \eqref{b:input} enter only at the two ends. This gives
\[
 W_n/W_h\le C(n/h) Z_n/Z_h
     \le C(n/h)q^{-j}\le C'(n/h)^{1-\log q/\log N}.
\]
Choose $\kappa$ strictly between zero and
$\min(1/4,\log 2/\log L,\log q/\log N)$.
When $h<H\le n$ apply the bound from $H$ to $n$ and use
$W_H/W_h\le C H$. If $n<H$, use $1\le W_h$ and $W_n\le H$.
Finally $w_n\asymp W_n$ transfers both bounds.
\end{proof}

\subsection{Changing direction at fixed time}

\begin{lemma}\label{b:near}
There is a constant $\delta>0$ such that for $d\in J_0$,
$e\in\R$ and all sufficiently large $n$, writing $A=A_n(d)$
and $w=w_n(d)$, we have
\begin{align}
 |v(e)-v(d)|\le a_0w/n
 &\ \Longrightarrow\
 |e-d|\le C/A,\quad w_n(e)\asymp w,\label{b:vel}\\
 |e-d|\le\delta/A
 &\ \Longrightarrow\
 |v(e)-v(d)|\le a_0w/n .\label{b:slope}
\end{align}
\end{lemma}

\begin{proof}
Set $v=v(d)$, $v'=v(e)$, $A'=A_n(e)$ and $s=A/n$.
Under the hypothesis of \eqref{b:vel}, \eqref{b:inradius} puts
$v'$ in $I_d(s)$. Thus $e=g'(v')\in J_1$ and
$|e-d|\le C/A$ by \eqref{b:gradient}. For $y\in I_d(s)$,
\[
 \psi_e(y)=\psi_d(y)-\psi_d(v')+(e-d)(y-v')
 \le s+(C/A)\ell_d(s)\le C_1 s
\]
by \eqref{b:input}, with $C_1\ge1$. Write $r=A'/A$.
Contracting $I_e(C_1s)$ towards $v'$ if $r<C_1$, and using
inclusion otherwise, gives
\[
 \ell_e(A'/n)\ge \min(1,r/C_1)\ell_d(s).
\]
Hence $r^2\ge c\min(1,r/C_1)$ by \eqref{b:input}, so $r\ge c'>0$.
This lower bound uses only that the two slopes belong to $J_1$
and satisfy the velocity bound with the first slope as center.
If $r\ge1$ then $w_n(e)\ge w_n(d)$, and the same velocity bound
holds with $e$ as center. Interchanging the slopes gives
$1/r\ge c'$. This proves \eqref{b:vel}.

For the converse put $R=a_0 w_n(d)/n$. By \eqref{b:input} and
Lemma~\ref{b:power}, for an integer $M>1$,
\[
 \ell_d(s_{Mn})\le C W_{Mn}/(Mn)
     \le C' M^{-\kappa} w_n(d)/n .
\]
Fix $M$ large enough that this is less than $R$. Since the interval
contains $v$, neither $x_-=v-R$ nor $x_+=v+R$ lies in it.
Both are interior by \eqref{b:inradius}. Thus
$\psi_d(x_\pm)>s_{Mn}\ge s/M$ by monotonicity of $A_n$.
The tangents at these two points, evaluated at $v$, give
\[
 \min\{g'(x_-)-d,\,d-g'(x_+)\}
 \ge \frac{s}{MR}=\frac{1}{M a_0 A}.
\]
Take $\delta=1/(2M a_0)$. The decreasing order of $g'$ puts
$v(e)$ between $x_-$ and $x_+$ whenever $|e-d|\le\delta/A$.
\end{proof}

Together with \eqref{b:input}, Lemmas~\ref{b:power}
and~\ref{b:near} give \eqref{eq:scales}--\eqref{eq:converse}.
In particular the upper power makes $w_n(d)/n\to0$ uniformly
on compact slope intervals.

\section{Stationary paths in a moving window}\label{app:visits}

\subsection{A whole interval of terminals}
\begin{proof}[Proof of Proposition~\ref{prop:visitor}]
Translate the slab to $[0,n]$. Write $W=W_n(d)$, $A=A_n(d)$ and
$v=v(d)$. First require that the moving coordinate of the terminal
belong to a specified interval of length $W$. Take $i_*$ on layer
zero within one unit of its center in moving coordinates. Include
$d$ and both endpoints $s_\pm$ of $\loc_n(d)$ among the finitely
many slopes. At slope $s$ the variational problem at terminal $j$
maximizes $S_d(\pi)+Y_i^s$ over paths from layer zero to $(n,j)$,
where $i$ denotes the start and
\[
 Y_i^s=H^s_0(i)-H^s_0(i_*)-d(i-i_*).
\]
This follows from \eqref{eq:update} by subtracting the common charge
$H^s_0(i_*)+nb(d)+d(j-i_*)$. All stationary traces are maximizers.

By order, $|Y_i^s|$ is at most $\rho_n|i-i_*|$ plus the larger of
the absolute centered deviations at the two outer slopes, each
centered at its own mean. Apply \eqref{a:osc} to these profiles
on $|i-i_*|\le lW$ for $l=1,2,4,\ldots$. Since $\sqrt W\asymp A$,
the probability of exceeding $(z+\delta l/2)A$ at either slope
is at most $C\exp[-c(z+\delta l/2)/\sqrt l]$ for each $l$.
Sum as in Lemma~\ref{a:confinement} and use the least admissible
$l$ for each position. For any fixed $\delta>0$, except on a set of
probability at most $C\exp(-c\sqrt z)$, simultaneously for all $s,i$,
\begin{equation}\label{v:pin}
 |Y_i^s|\le CzA+(\varepsilon+\delta)A|i-i_*|/W .
\end{equation}
By Lemmas~\ref{a:strip} and~\ref{a:comparison} we can also require
$S_d(\pi)\le CzA-\alpha A\,\ddiam_d\pi/W$ for all paths to these
terminals, with the same bound on the exceptional probability.
Since $|i-i_*|\le\ddiam_d\pi+2W$, choosing
$\varepsilon+\delta<\alpha/2$ gives
\begin{equation}\label{v:upper}
 S_d(\pi)+Y_i^s\le CzA-\tfrac12\alpha A\,\ddiam_d\pi/W .
\end{equation}

If the interval contains no terminal there is nothing to prove.
For the lower comparison use one terminal $j_*$ in the interval.
Lemma~\ref{a:confinement} at $d$ bounds the absolute maximum value
with pin $j_*-c_n$ by $CzA$. This pin lies within $CW$ of $i_*$
by Lemma~\ref{a:comparison}, so \eqref{v:pin} allows us to change
the pin. For $s=d$ the maximum value at $j$ minus that at $j_*$
is exactly
\[
 H_n^d(j)-H_n^d(j_*)-d(j-j_*).
\]
By \eqref{a:osc} on this final layer it is bounded in absolute
value by $CzA$ simultaneously throughout the interval, with failure
probability at most $C\exp(-cz)$. Thus the maximum at $d$ is
at least $-CzA$ at every terminal. By \eqref{v:upper} each of its
optimizers has diameter at most $CzW$, and by \eqref{v:pin} has
bare score at least $-CzA$. Testing that optimizer at each $s$
gives the same lower bound, up to a constant, for every maximum.
Use \eqref{v:upper} again for the diameter and \eqref{v:pin} for
the score. This proves \eqref{eq:visit} with a terminal in the
interval. There was no union bound over either sites or slopes.

\smallskip\noindent
\emph{Visits.}
Choose a test terminal to the right of the prescribed window at
distance between $DzW$ and $DzW+1$ in moving coordinates. Take its
trace at $s_-$. If a trace with terminal still farther right visits
the window, order in slope and position forces the test trace to
be at or to the left of the right edge at the visiting time.
Its diameter is then at least $DzW$. The previous bound at the
test terminal excludes this outside probability $C\exp(-c\sqrt z)$
for a sufficiently large fixed $D$. Use a left test terminal at
$s_+$ for the other side. The remaining terminals are covered by
$O(1+z)$ deterministic intervals of length $W$. Apply the first part
on these intervals and decrease $c$ to absorb the polynomial cost.
\end{proof}

\subsection{Loss of distinct ancestors}
\begin{proof}[Proof of Proposition~\ref{prop:scale}\textup{(iv)}]
We can now use Proposition~\ref{prop:pack}. Its proof uses only
parts \textup{(i)} and \textup{(iii)} of
Proposition~\ref{prop:scale} and Proposition~\ref{prop:visitor}.
For a single slope $d$ take the traces of $W_{3m}$ consecutive
terminals on the upper layer of a $3m$-step slab. They all visit
one window at that layer. Two traces meeting anywhere have the
same earlier ancestors because the parent map at this slope is
single valued. Thus the number of distinct ancestors at the bottom
is at most the number of distinct middle restrictions. Its expectation
is bounded by a constant by \eqref{eq:packtail}. On the other hand,
order and stationarity give its exact expectation
\[
 1+(W_{3m}-1)R_{3m}(d)
\]
by counting adjacent changes. Since $W_{3m}\ge c\sqrt m$,
$R_{3m}(d)\to0$. The events of distinct ancestors decrease with
the depth, which proves the limit through all integers.
\end{proof}

\section*{AI USE DECLARATION}
This manuscript adapts and reorganizes arguments in
\cite{notes,landscape,strong,draft} for the uniform law. In particular
the birth representation, counting of middle paths and localization
by resampling appear in the December 21 working draft. The public
research materials of A.~Bou-Rabee, Z.~Yang, L.~Zhang and contributors
in \cite{history} carry a
\href{https://creativecommons.org/licenses/by/4.0/}{CC BY 4.0}
license for text and an MIT license for code, subject to the
exceptions recorded there. The exposition, notation and proofs
have been revised. The supplement retains the upstream license.

OpenAI ChatGPT and Codex agents assisted in developing the mathematical
arguments and writing the Lean proofs, including the joint count in
Section~\ref{s:joint}, the injection in Section~\ref{s:birth},
the transfer and tail bounds in Sections~\ref{s:localize}--\ref{s:finish},
the extensions in Section~\ref{s:spatial} and the proofs in the
appendices. AI agents also prepared the manuscript, diagram,
literature comparison and verification records and carried out
separate critical readings. The author takes responsibility for
the content of this paper, including the proofs and the attribution
of earlier work.

\end{document}